\documentclass[aip,cha,reprint,amsmath,amssymb,floatfix]{revtex4-2}
\usepackage[T1]{fontenc}
\usepackage[utf8]{inputenc}
\usepackage[english]{babel}
\usepackage{graphicx}
\begin{document}
\title{Waveforms and functional constraints in a circadian oscillator}
\author{Quentin Thommen}
\email{quentin.thommen@univ-lille.fr}
\thanks{ORCID: \href{https://orcid.org/0000-0002-0373-9199}{0000-0002-0373-9199}}
\affiliation{CRCLille--Cancer Research Center of Lille, Universit\'e de Lille, UMR 9020 CNRS, Inserm U1366, CHU de Lille, France}
\begin{abstract}
Circadian oscillations vary widely in shape despite sharing a period of about 24 h. We examine the relationship between waveform and clock function in a minimal model of the TOC1--CCA1 regulatory loop in the microalga \textit{Ostreococcus tauri}, where nonlinearity arises from degradation saturation and transcriptional cooperativity. At fixed cooperativity, increasing saturation from intermediate levels improves tolerance to mismatch between the intrinsic period and the light cycle at the expense of temperature compensation in the perturbation scenarios considered. Local relaxation also accelerates, yet recovery from a large shift in the light schedule can be slow. In contrast, increasing cooperativity along a contour that preserves the fraction of the cycle spent in decline by CCA1 protein leads to a deterioration across all five measures of performance. The functional trade-offs thus depend on the path through kinetic parameter space. A closer fit to the reconstructed profiles of \textit{Ostreococcus} does not systematically improve clock function. The distribution of nonlinearities within the molecular loop provides functional information not captured by waveform descriptors alone.

\end{abstract}
\maketitle

\begin{quotation}
\noindent\textbf{Which comes first, waveform or function? The shape of a biological rhythm may affect how well a clock keeps time, while the demands of timekeeping may favor particular shapes. A clock must follow the day--night cycle while maintaining a nearly constant period despite changes in temperature. By varying the kinetics within a model of a microalgal clock, we find that similar-looking rhythms can be associated with very different levels of performance. To understand how the clock works, we need to consider not only the shape of its oscillations, but also how they are generated.}
\end{quotation}

\section{Introduction}\label{sec:intro}

Molecular models of circadian clocks generate a wide variety of oscillations with periods close to 24 h, from nearly sinusoidal profiles to narrow peaks separated by long intervals of low concentration. The shape of these oscillations reflects the biochemical mechanisms of the regulatory loop, but it may also play a role in how the clock functions. To what extent, then, can the waveforms observed in biological clocks be understood in terms of the functions they must fulfill?

A circadian clock faces two seemingly opposite demands: it must respond to some changes in its environment while remaining insensitive to others. It must keep time with the day--night cycle even when its free-running period differs from 24 h. Experiments in which the light schedule is shifted also reveal how quickly the clock can adjust to a change in timing~\cite{Reddy2002}. Yet the free-running period generally varies little with temperature, despite the temperature dependence of the underlying biochemical reactions~\cite{Hastings1957}. Such temperature compensation can arise when different reactions have opposing effects on the period~\cite{Kurosawa2005}.

How an oscillator responds to a perturbation depends on its dynamics throughout the cycle. The shape of the phase response curve, for instance, contributes to the robustness of entrainment~\cite{Pfeuty2011}. Temperature-dependent waveform distortion has been linked to temperature compensation~\cite{Gibo2019}, and its relationship with synchronization has been examined in the Goodwin model~\cite{Gibo2025}. Do the different functional requirements of a clock favor similar waveforms? The waveform of a limit cycle does not fully determine its response to perturbations. In a molecular oscillator, however, both the waveform and the response properties arise from the same underlying kinetics. How independently can they vary within a prescribed regulatory architecture?

To address these questions, we start from a model of the circadian clock of \textit{Ostreococcus tauri}, a unicellular photosynthetic microalga. Experimental studies of two clock genes, TOC1 and CCA1, revealed an interaction between CCA1 and the promoter of TOC1~\cite{Corellou2009}. A model of the regulatory loop between the two genes reproduces temporal profiles reconstructed from gene expression and luminescence measurements~\cite{Morant2010} and has been used to study entrainment by light~\cite{Thommen2010}. Within this molecular architecture, two mechanisms introduce nonlinearities: transcriptional cooperativity and saturation of degradation.

We construct a two-parameter model in which the roles of these two mechanisms can be compared without changing the molecular architecture. The onset of oscillations, the nature of the bifurcation, and the initial departures from a sinusoidal waveform can all be studied analytically. We compare two ways of varying the nonlinear kinetics: changing degradation saturation at fixed cooperativity, and varying both mechanisms while preserving a temporal feature of the oscillations. This comparison allows us to examine whether functional trade-offs follow changes in waveform or depend on how nonlinearities are distributed within the regulatory loop. We then relate these functional properties to agreement with the reconstructed waveforms of \textit{Ostreococcus}.

\section{Model and dynamical regimes}\label{sec:model}

\begin{figure*}[t]
\includegraphics[width=.94\textwidth]{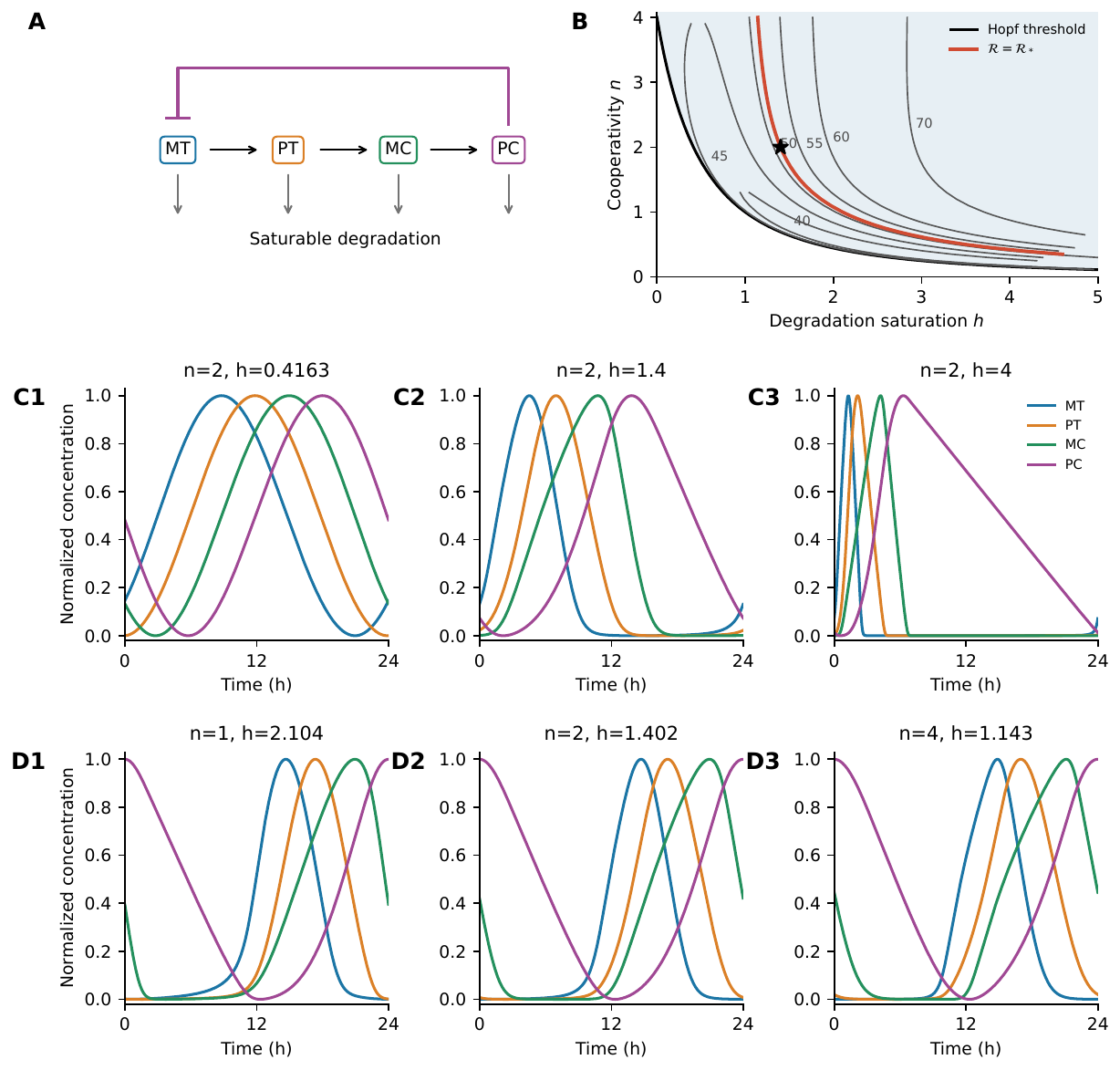}
\caption{Diversity of free-running oscillations within a fixed molecular architecture. (A) TOC1--CCA1 feedback loop with saturable degradation (vertical arrows); $M_T$, $P_T$, $M_C$, and $P_C$ denote TOC1 and CCA1 mRNAs and proteins (variables $x,y,z,w$ in the equations, respectively). (B) Hopf threshold (black line), region of fixed-point instability (colored background), and contours of the fraction $\mathcal R$ of the cycle spent in decline by CCA1 protein (in percent). The red line corresponds to $\mathcal R_*=51.36\,\%$; the star marks the reference regime at $n=2$, $h=1.40172$, obtained by fitting the biological waveforms (Fig.~\ref{fig:referencefit}). (C1--C3) Profiles for $n=2$ at three levels of saturation. (D1--D3) Profiles at $\mathcal R=\mathcal R_*$ for $n=1,2,4$; the time origin is the maximum of $P_C$. All periods are rescaled to 24 h and each concentration to $[0,1]$ using its own minimum and maximum.}\label{fig:continuum}
\end{figure*}

The model of Morant \textit{et al.}~\cite{Morant2010} describes the regulatory loop between the TOC1 and CCA1 genes (Fig.~\ref{fig:continuum}A). TOC1 protein activates the transcription of CCA1, whose protein in turn represses the transcription of TOC1. Translation rates are proportional to the corresponding mRNA concentrations, and all four molecular species are degraded according to Michaelis--Menten kinetics.

To isolate the role of the nonlinearities, we simplify the model by using the fixed-point concentrations as units: $x$ and $y$ denote TOC1 mRNA and protein, respectively, and $z$ and $w$ denote CCA1 mRNA and protein. We omit constitutive transcription and set the transcriptional regulation thresholds to 1. Both regulatory interactions are assigned the same Hill coefficient $n$, and all four species share a common Michaelis constant and maximal degradation rate in their normalized units. The synthesis coefficients are then determined by the balance of fluxes at the fixed point. With a common unit of time, the equations read
\begin{subequations}\label{eq:autonomous}
\begin{align}
 \dot{x}&=\frac{h}{1+h}\,\frac{2}{1+w^n}-\frac{hx}{1+hx},\\
 \dot{y}&=\frac{h}{1+h}x-\frac{hy}{1+hy},\label{eq:tocprotein}\\
 \dot{z}&=\frac{h}{1+h}\,\frac{2y^n}{1+y^n}-\frac{hz}{1+hz},\\
 \dot{w}&=\frac{h}{1+h}z-\frac{hw}{1+hw},
\end{align}
\end{subequations}
where the dot denotes differentiation with respect to the rescaled time $\tau$. The concentrations are nonnegative, and the real parameter $n>0$ measures effective transcriptional cooperativity, whereas $h>0$ is the ratio of the fixed-point concentration to the Michaelis constant. As $h$ increases, degradation kinetics near the fixed point change from nearly linear to saturated. The symmetry of the parameters lets us examine the nonlinearities within the same molecular loop. Kinetic asymmetries will be reintroduced later (Appendix~\ref{app:bio}).

The resulting four-variable system has two parameters, which can be varied independently in the equations, although they need not represent two equally accessible degrees of freedom in a biological clock.

To compare the oscillators, we set the free-running period to 24 h at $20\,^{\circ}\mathrm C$. We denote the period in reduced time by $T$, and its value at the nominal temperature by $T_0$. The nominal physical time is $t=(24\,\mathrm h)\tau/T_0$. The regimes we compare thus share the same normalized fixed point and nominal period. A change in the timescale then allows us to vary the intrinsic free-running period $T_i$ without changing the free-running cycle in concentration space, by setting $t=T_i\tau/T_0$.

To connect this family of oscillators with the biological waveforms, we take as our reference the profiles reconstructed by Morant \textit{et al.}~\cite{Morant2010} from gene expression measurements for mRNAs and from fits to luminescence time series for proteins. We use the same temporal markers, namely the times at which concentrations cross 20 and 80\,\% of their amplitude on the rising and falling parts of the cycle. The waveform error $E_M$ is the root-mean-square discrepancy between these markers after a common time shift (Appendix~\ref{app:bio}), independently of absolute amplitudes. At $n=2$, minimizing this error with respect to saturation gives $h=1.40172$, the reference regime marked by the star in Fig.~\ref{fig:continuum}B. Its normalized waveforms are shown in Fig.~\ref{fig:referencefit}. This provides a biological point of reference for the functional comparisons that follow.

\subsection{Light and temperature}

In earlier models of the \textit{Ostreococcus} clock, one of the ways in which light acts is by altering the stability of clock proteins~\cite{Thommen2010}. Modeling the responses to blue and green light suggests a role for TOC1 phosphorylation in regulating its stability and activity~\cite{Thommen2015}. We therefore use degradation of TOC1 protein as the pathway through which light acts on the clock, modifying only Eq.~\eqref{eq:tocprotein}:
\begin{equation}
 \dot{y}=\frac{h}{1+h}x-(1-\epsilon L)\frac{hy}{1+hy},
 \label{eq:light}
\end{equation}
where $D$ is the fraction of the 24-h cycle spent in light. With dawn at $t=0$, $L(t)=1$ when $0\leq t\bmod(24\,\mathrm h)<(24\,\mathrm h)D$ and 0 otherwise. We set $\epsilon=0.05$, so that light reduces the TOC1 degradation flux by 5\,\%. Light thus produces the same proportional change in all oscillators, rather than the same absolute change in flux. For an intrinsic free-running period $T_i$, the relative mismatch is $\eta=T_i/(24\,\mathrm h)-1=(\nu_{\rm ext}-\nu_i)/\nu_i$, where $\nu_{\rm ext}=1/(24\,\mathrm h)$ and $\nu_i=1/T_i$. Varying $T_i$ amounts to rescaling the rates of all reactions together, leaving $n$ and $h$ unchanged.

Temperature, in contrast, acts on all reactions. We assign an activation energy $E_s$ to synthesis reactions and $E_d$ to degradation reactions, leaving the other parameters unchanged. At absolute temperature $\Theta=(\vartheta+273.15)\,\mathrm K$, where $\vartheta$ is the numerical temperature in degrees Celsius, the Arrhenius factors relative to $\Theta_0=293.15$ K are
\begin{equation}
 Q_j(\Theta)=\exp\!\left[\frac{E_j}{R_g}\left(\frac{1}{\Theta_0}-\frac{1}{\Theta}\right)\right],
 \quad j=s,d,
 \label{eq:arrhenius}
\end{equation}
where $R_g$ is the gas constant. The synthesis and degradation fluxes are multiplied by $Q_s$ and $Q_d$, respectively. If the activation energies were equal, temperature would merely rescale time. We therefore choose $Q_{10,d}=Q_d(303.15\,\mathrm K)=2$ and $r=E_s/E_d=1.4$, giving $Q_{10,s}=2^{1.4}\simeq2.64$. The factors refer to the change from 20 to $30\,^{\circ}\mathrm C$ and define a comparison scenario rather than reflect measurements in \textit{Ostreococcus}. We also consider $r=1.3$ and $1.5$ (Appendix~\ref{app:numerics}). The same perturbation factors are applied to all oscillators, without readjusting their periods when temperature changes.

\begin{figure*}[t]
\includegraphics[width=.85\textwidth]{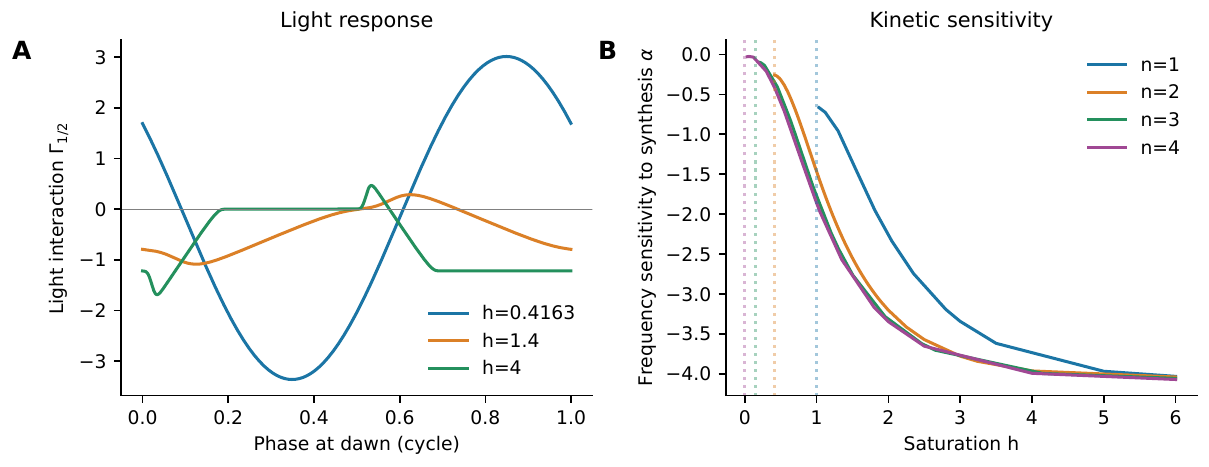}
\caption{Infinitesimal responses to two kinetic perturbations. (A) Interaction function $\Gamma_D(\phi)$ for a photoperiod $D=1/2$, computed for the three cycles in Fig.~\ref{fig:continuum}C ($n=2$). The phase origin is that of the numerical orbit; the horizontal line denotes zero mismatch. (B) Logarithmic sensitivity $\alpha$ of the free-running frequency to uniform scaling of the four synthesis terms, for $n=1,2,3,4$. Vertical dotted lines mark the local Hopf thresholds for the different cooperativities. The curves are obtained from the free-running cycles and their adjoints, without fitting parameters to the functions being studied.}\label{fig:mechanisms}
\end{figure*}

\subsection{Free-running oscillations}\label{sec:dynamics}

Both transcriptional cooperativity and degradation saturation favor the onset of oscillations~\cite{Kurosawa2002,Morant2010}. At the fixed point, the dominant eigenvalues are $\lambda_\pm=\frac{h}{1+h}[\sqrt{n}/2-1/(1+h)\pm\mathrm i\sqrt{n}/2]$. The Hopf threshold is therefore given by
\begin{equation}
 n(1+h)^2=4.\label{eq:hopf}
\end{equation}
This is the form taken by the secant criterion in our symmetric model~\cite{Thron1991}. At fixed $n$, a regular positive Hopf threshold exists for $0<n<4$. For $n=4$ the limiting threshold is at $h=0$, which is singular in the original time units. The fixed point is unstable when $n(1+h)^2>4$ (in particular, for all $h>0$ if $n\geq4$), and the bifurcation at a positive threshold is supercritical (Appendix~\ref{app:hopf}). Saturable degradation can thus give rise to oscillations even in the absence of cooperativity ($n=1$, threshold $h=1$; Fig.~\ref{fig:continuum}B).

Close to the threshold, the oscillations are nearly sinusoidal. As $h$ increases, the waveforms become distorted, until at high saturation some species reach high concentrations only during a brief part of the cycle (Fig.~\ref{fig:continuum}C). A lengthening of the declining phase of protein oscillations with increasing temperature has been associated with temperature compensation in models~\cite{Gibo2025}. For the cycles studied here, which have one maximum and one minimum of CCA1 protein, we characterize the temporal asymmetry by the fraction of the period during which its concentration decreases,
\begin{equation}
 \mathcal R=\frac{T_{\downarrow}}{T},
 \label{eq:R}
\end{equation}
where $T_{\downarrow}$ is the time between the maximum of $w$ and the next minimum, and $T$ is the free-running period, both in reduced time. For a sinusoid, $\mathcal R=1/2$. Near the Hopf bifurcation, with $\mu=n(1+h)^2-4$,
\begin{equation}
 \mathcal R=\tfrac12+K(h_H)\sqrt{\mu}+O(\mu),
 \label{eq:Rhopf}
\end{equation}
where $h_H=2/\sqrt n-1>0$ for $0<n<4$ and $K(h_H)<0$ (Appendix~\ref{app:morph}). The declining fraction thus initially decreases. Continuing the stable limit cycles numerically toward increasing $h$, we find that $\mathcal R$ goes through a minimum before increasing again (Appendix~\ref{app:morph}). The contours of constant $\mathcal R$ (Fig.~\ref{fig:continuum}B) do not follow those of constant $\mu$ (Appendix~\ref{app:morph}): the shape of the oscillations is not determined solely by this measure of the distance from the bifurcation.

Alternatively, we can vary both $n$ and $h$ while keeping $\mathcal R$ constant. The three cycles in Fig.~\ref{fig:continuum}D have the same declining fraction for CCA1 protein, and their normalized profiles are fairly similar. This gives us a second way to compare clock functions, distinct from varying degradation saturation alone.
\begin{figure*}[t]
\includegraphics[height=.61\textheight]{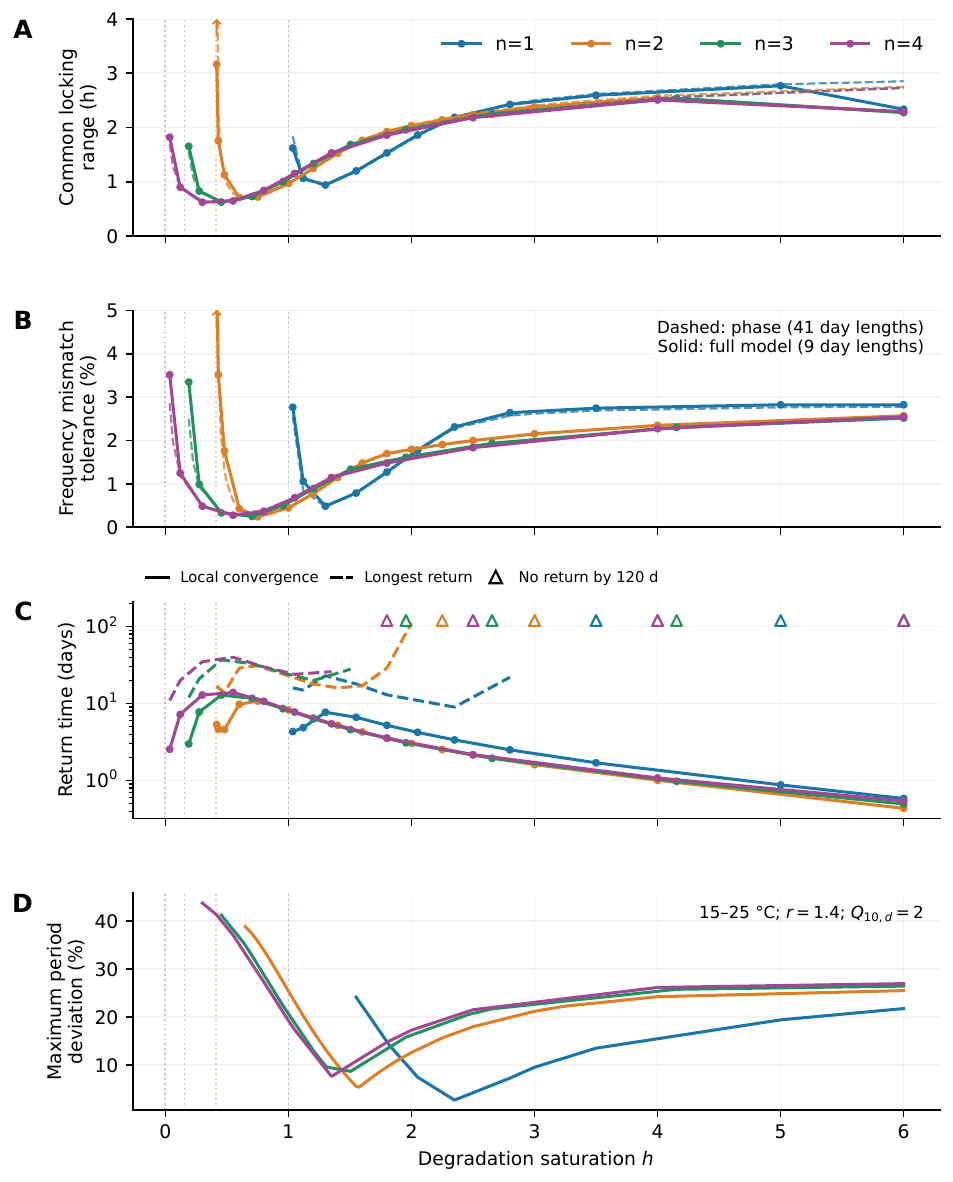}
\caption{Dependence of circadian functions on degradation saturation $h$ for four values of transcriptional cooperativity $n$. (A) Width of the common range over which stable entrained states exist. (B) Centered margin, the mismatch tolerated in both directions from resonance. Range width is expressed in hours of intrinsic free-running period; day lengths span 8 to 16 h. Dashed lines: phase reduction (41 photoperiods); solid lines: union of the branches found with the full equations (9 photoperiods). Arrows in A and B indicate values near the Hopf bifurcation that lie beyond the plotted vertical limits (see Fig.~\ref{fig:reparamR}). (C) Characteristic time for local relaxation after a small displacement (solid lines) and time to return after shifting dawn by $\pm2$ or $\pm4$ h (the longest of the four return times, shown as a dashed line if all four returns are observed). Triangles indicate that at least one return was not observed within 120 days. Days and nights both last 12 h. In A--C, $\epsilon=0.05$ and the nominal temperature is used. (D) Maximum relative deviation of the free-running period from 24 h between $15$ and $25\,^{\circ}\mathrm C$ (in steps of $0.5\,^{\circ}\mathrm C$, with $r=1.4$ and $Q_{10,d}=2$), wherever the cycle is confirmed at all temperatures. Vertical dotted lines indicate the Hopf thresholds. The protocols are described in Appendix~\ref{app:numerics}.}\label{fig:functions}
\end{figure*}

\subsection{Responses to environmental perturbations}\label{sec:responses}

The effect of light depends on the phase $\phi$ of the free-running cycle at dawn (expressed in cycles). In the weak-coupling limit, $\Gamma_D(\phi)$ measures the phase advance or delay induced by light between dawn and dusk, per unit coupling strength (Appendix~\ref{app:phase}). When the oscillations are nearly sinusoidal, so is the response to light (Fig.~\ref{fig:mechanisms}A). At high saturation, however, light has a strong effect at some phases and very little effect at others.

Saturation also alters the response to temperature. Increasing the rates of all reactions shortens the period, but increasing synthesis rates alone lengthens it, with a stronger effect as degradation becomes more saturated (see the logarithmic sensitivity $\alpha$ of the free-running frequency in Fig.~\ref{fig:mechanisms}B). Temperature compensation can arise from these opposing effects~\cite{Kurosawa2005}. The temperature dependence of the period has zero slope at $20\,^{\circ}\mathrm C$ when $1+(r-1)\alpha=0$ (Appendix~\ref{app:phase}). For $r=1.4$, the condition $\alpha=-2.5$ can be met in all four families of oscillators. We now turn to the functions of the clock over finite ranges of periods and temperatures.

\section{Functional trade-offs at fixed cooperativity}\label{sec:tradeoff}

We first vary the degree of degradation saturation while keeping cooperativity fixed, as if the transcriptional response of the clock were prescribed. As Fig.~\ref{fig:functions} shows, increasing saturation does not benefit all clock functions in the same way. In particular, the changes in performance around intermediate levels of saturation reveal competing functional requirements.

\subsection{Entrainment range}

The clock must follow a 24-h light cycle even when its free-running period differs from 24 h. The response to seasonal changes in photoperiod has previously been studied in \textit{Ostreococcus}~\cite{Thommen2012}. For each day length sampled between 8 and 16 h, we determine the intrinsic free-running periods $T_i$ for which a stable entrained state exists. The intersection of these ranges gives the common entrainment range, whose width is shown in Fig.~\ref{fig:functions}A (see Appendix~\ref{app:numerics}). Whether such a state can be reached after a change in photoperiod is a separate question. For $n=2$ and $h=0.75$, the range found extends from 23.34 to 24.06 h in intrinsic free-running period, giving a width of 0.72 h.

Near the Hopf bifurcation, the entrainment range is wide, particularly in the phase-reduction results. In this regime, however, phase reduction becomes less reliable as relaxation toward the free-running cycle slows down. The two methods also sample different sets of photoperiods. Farther from the bifurcation, the range narrows to a minimum and then widens as saturation increases, although this trend need not remain monotonic at high saturation.

\begin{figure*}[t]
\includegraphics[height=.61\textheight]{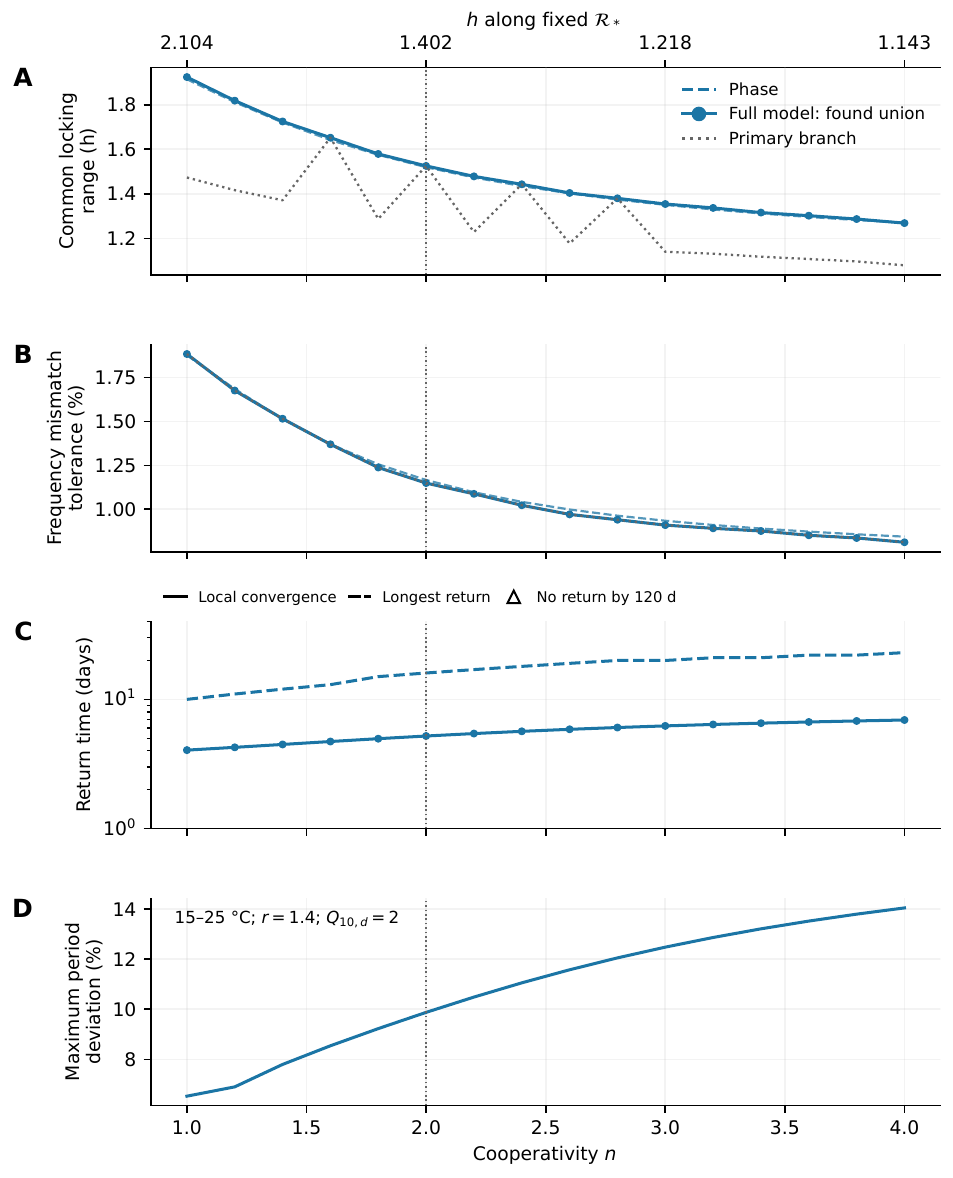}
\caption{Circadian functions along the contour $\mathcal R_*=51.36\,\%$ in Fig.~\ref{fig:continuum}B. The horizontal axis is the cooperativity $n$, with the corresponding degradation saturation $h$ shown on the upper axis. The observables and perturbations are the same as in Fig.~\ref{fig:functions} ($\epsilon=0.05$, $r=1.4$, $Q_{10,d}=2$). (A) Width of the common range over which stable entrained states exist and (B) centered margin (about resonance): phase reduction (dashed lines), union of the branches found with the full equations (solid lines), and main branch alone (gray dotted lines). (C) Local relaxation time (solid line) and longest of the four return times after shifting dawn (dashed line). (D) Thermal error between 15 and $25\,^{\circ}\mathrm C$. The vertical line marks the fit at $n=2$.}\label{fig:fixedR}
\end{figure*}

\subsection{Tolerance to frequency mismatch}

But how much of the entrainment range lies on either side of resonance? We therefore also consider the largest relative deviation of the free-running period from 24 h that the clock can tolerate in either direction at every sampled photoperiod: the centered margin (Fig.~\ref{fig:functions}B). A margin of 1\,\%, for example, means that a stable entrained state exists for every free-running period between 23.76 and 24.24 h at each of the tested photoperiods. For $n=2$, the margin increases from $0.24$ to $2.35\,\%$ as $h$ increases from 0.75 to 4.

\subsection{Reentrainment time}

The entrainment ranges tell us where stable entrained states exist, but not how quickly the clock adjusts to a change in timing. Starting from a clock entrained to a cycle of 12 h of light and 12 h of darkness, we compare two ways of characterizing its return to the entrained state. For the same nominal regime, we measure the characteristic relaxation time following a small displacement and the time needed to reentrain after advancing or delaying the light cycle by 2 or 4 h (Fig.~\ref{fig:functions}C). In the latter case, the clock must return to within 5\,\% of the amplitude of each oscillation and remain within this tolerance. The dashed lines show the longest of the four return times; triangles indicate cases in which at least one return was not observed within 120 days (Appendix~\ref{app:reset}).

At high saturation, local relaxation is fast: for $n=2$, the characteristic relaxation time falls from 5.22 to 0.44 days as saturation increases from $h=1.4$ to $h=6$. Yet recovery from a shift of several hours can be very slow. At $h=4$, the clock adjusts to a delay of 2 h within one day, whereas after an advance of the same magnitude, return to the entrained state is still not observed after 120 days. Of the 196 shifts tested, all delays lead to an observed return, but 24 of the 98 advances do not do so within the observation window.

The rate of phase drift plays an important part in the transients leading to reentrainment~\cite{Granada2009,Leloup2013}. The phase response in Fig.~\ref{fig:mechanisms}A suggests an explanation for the behavior seen here. A small shift leaves the clock close to its entrained phase, whereas a large advance can bring it into a part of the cycle where light has little effect (Fig.~\ref{fig:resetdetail}). Fast local relaxation thus need not translate into rapid adjustment to a change in the light schedule.

\subsection{Temperature compensation}

The response to temperature poses a different problem: the free-running period must remain nearly constant as reaction rates change. We measure the largest relative deviation of the free-running period from 24 h between 15 and $25\,^{\circ}\mathrm C$ (Fig.~\ref{fig:functions}D; Appendix~\ref{app:numerics}). For each value of $n$, this error is smallest at an intermediate level of saturation under the thermal perturbation considered here. At low saturation, the overall rescaling of reaction rates dominates. At high saturation, the effect of the additional temperature dependence of synthesis outweighs it. Near the bifurcation threshold, the curves are interrupted wherever oscillations are not confirmed over the entire temperature range.

Comparing panels B and D brings out a trade-off. For $n=2$, as $h$ increases from 1.4 to 4, the entrainment margin rises from $1.15$ to $2.35\,\%$, while the thermal error increases from $9.93$ to $24.24\,\%$. Using the phase-reduction estimate of the entrainment margin, we find the same trend in all 93 comparisons between the saturation giving the minimum thermal error and $h=4$, across 31 paths through kinetic parameter space and three closely spaced contrasts in activation energies ($r=1.3,1.4,1.5$; Appendices~\ref{app:numerics} and~\ref{app:bio}).

Changing the degree of degradation saturation affects both the shape of the oscillations and the functions of the clock. Do the same trade-offs arise if cooperativity and saturation are varied together in such a way as to preserve a feature of the waveforms?

\section{Waveforms and the origin of nonlinearities}\label{sec:waveforms}

\subsection{At fixed declining fraction}

To compare clock functions for waveforms with the same temporal asymmetry as measured by $\mathcal R$, we fix the declining fraction of CCA1 at $\mathcal R_*=51.36\,\%$, the value of the reference regime at $n=2$ (Fig.~\ref{fig:continuum}B). As cooperativity increases from 1 to 4 along this contour, saturation must decrease from 2.104 to 1.143. The normalized profiles remain similar, but the complete waveforms are not preserved: in particular, the maximum CCA1 concentration falls from 14.83 to 9.94 times its fixed-point value (Appendix~\ref{app:morph} and Fig.~\ref{fig:absR}). The mean harmonic distortion decreases from 17.54 to 15.06\,\%.

The functional changes along this path contrast with those found in the previous section. The common entrainment range narrows from 1.92 to 1.27 h (Fig.~\ref{fig:fixedR}A), and the centered margin decreases from $1.88$ to $0.81\,\%$ (panel B). The local relaxation time increases from 4.05 to 6.93 days, and the longest of the four reentrainment times increases from 10 to 23 days (panel C). The thermal error rises from $6.54$ to $14.04\,\%$ (panel D).

Along the contour, all five measures indicate a deterioration in performance with increasing $n$ across the sixteen points computed. The trade-offs seen at fixed cooperativity are thus absent along this second path through parameter space. Keeping the declining fraction constant does not ensure comparable performance, and neither does keeping $\mu$ constant (Fig.~\ref{fig:fixedmu}).

\subsection{Comparison with reference profiles}
\begin{figure*}[t]
\includegraphics[width=.90\textwidth]{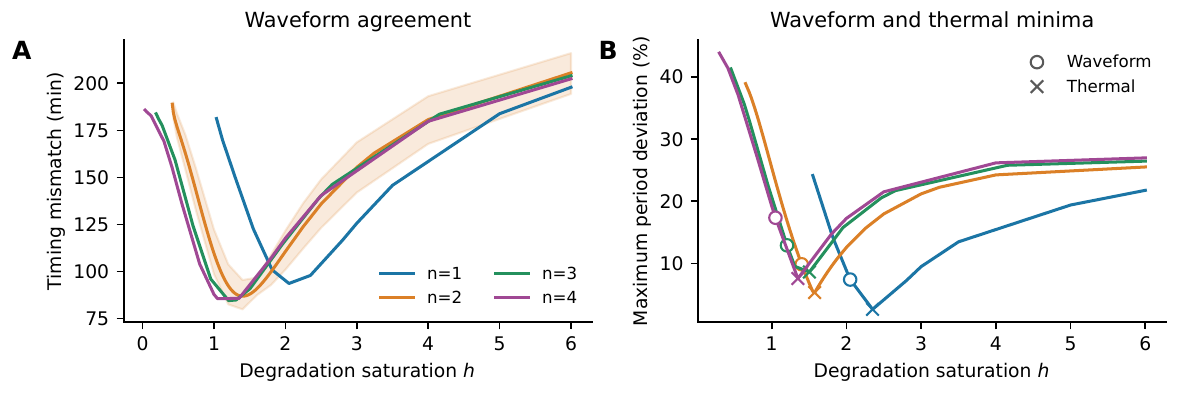}
\caption{Waveform agreement and temperature compensation. (A) Root-mean-square difference between the sixteen crossing times of the free-running oscillations and the reference profiles of Morant \textit{et al.}~\cite{Morant2010} after a common time shift (in min), for the four cooperativities. The shaded region shows the range of errors for the sampled variants with moderate kinetic asymmetries at $n=2$. (B) Thermal error $E_T$ in the scenario of Fig.~\ref{fig:functions}D; circles mark $E_T$ at the saturation minimizing $E_M$ for each family, and crosses mark the sampled minima of $E_T$.}\label{fig:biology}
\end{figure*}

We can now return to the biological waveforms that defined the reference regime and relate waveform agreement to the functional properties explored above. Figure~\ref{fig:biology}A shows how waveform agreement varies with saturation for each of the four cooperativities. In each family, the smallest waveform error on the sampled grid occurs at intermediate saturation, but the minima of the waveform and thermal errors occur at different values of saturation (panel B). The reference fit at $n=2$ has a waveform error of 87 min at $h\simeq1.402$, whereas the minimum thermal error for this family occurs at $h=1.575$. Even at the reference fit, some features remain poorly reproduced, particularly the TOC1 mRNA peak and the CCA1 protein profile (Fig.~\ref{fig:referencefit}A,B).

The variants with moderate kinetic asymmetries allow us to compare waveform and function directly (Table~\ref{tab:pairs}). Two oscillators whose temporal markers differ by only 11.3 min in the root-mean-square sense have similar entrainment margins (1.76 and 1.74\,\%), but thermal errors of 6.08 and 12.90\,\%. Conversely, two oscillators separated by 45.45 min have similar margins (1.71 and 1.93\,\%) and thermal errors (11.68 and 12.44\,\%). Thus, closely matching profiles need not have similar functional properties, and less similar profiles can have comparable entrainment margins and thermal errors.

Finally, at $n=2$, we allow an additional adjustment of the TOC1 mRNA timescale. Going from the symmetric model S2 ($h=1.40172$) to the asymmetric model A2 ($h=1.13335$), in which the right-hand side of the TOC1 mRNA equation is multiplied by $\kappa=25.31$ before rescaling the period to 24 h, reduces the waveform error from 86.9 to 43.6 min (Fig.~\ref{fig:bioextra}). Yet the entrainment margin estimated by phase reduction decreases from $1.17$ to $0.64\,\%$, and the local relaxation time increases from 5.21 to 6.53 days. Temperature compensation worsens for $r=1.4$ but improves for $r=1.5$. Better agreement with the reference waveforms is therefore not accompanied by a systematic improvement in clock function.

\section{Discussion}\label{sec:discussion}
\subsection{Waveforms, nonlinearities and clock function}
At fixed cooperativity, increasing degradation saturation from intermediate levels improves tolerance to mismatch between the intrinsic period and the light cycle at the expense of temperature compensation in the perturbation scenarios studied here. Gibo \textit{et al.}~\cite{Gibo2025} linked temperature-induced waveform distortions to both compensation and synchronization in the Goodwin model. Other studies have examined the relationship between period robustness and phase plasticity under the same perturbation~\cite{Hatakeyama2015}, as well as that between temperature compensation and thermal entrainment~\cite{Bodenstein2012}. Here, it is the nominal kinetics that we vary: we compare paths through parameter space within a single molecular architecture, applying the same contrast in thermal sensitivities and the same proportional modulation of TOC1 degradation by light. High saturation also accelerates local relaxation, yet adjustment to a change in the light schedule can remain slow. Intermediate saturation thus defines a region of compromise between clock functions, though it does not ensure sufficient temperature compensation for a biological clock.

A functional trade-off along one direction in parameter space does not necessarily imply an intrinsic conflict between the corresponding clock functions. In our model, the competing requirements found when saturation alone is varied give way to a joint deterioration in performance as cooperativity increases at fixed declining fraction. The interpretation of a trade-off therefore depends on which kinetic degrees of freedom are accessible. Amplitudes and transverse relaxation, both known to play a role in entrainment~\cite{Abraham2010}, are not constrained by fixing $\mathcal R$. Indeed, in Poincar\'e oscillators, changing the phase dynamics away from the cycle can alter the response to coupling even when the free-running oscillations are identical~\cite{DelOlmo2024}. In our molecular loop, the relative contributions of the two sources of nonlinearity thus provide information beyond that contained in the waveform descriptor. The comparisons between asymmetric variants also have implications for the construction of molecular oscillator models. Agreement with free-running temporal profiles constrains the dynamics along the observed cycle, but can leave considerable freedom in the response to environmental perturbations. A better waveform fit should therefore not be taken as evidence of improved functional agreement without independent perturbation data.

Varying cooperativity allows us to explore the roles of the two sources of nonlinearity, although its biological accessibility is less clear. A Hill coefficient may describe effective cooperativity, yet its value still depends on the underlying molecular mechanisms of regulation. For a given transcriptional machinery, adjusting the degree of degradation saturation is a more direct possibility, for instance through changes in the ratio of concentrations to Michaelis constants. Whether the degradation of all four species can be adjusted together as in the symmetric model remains open. How the nonlinearities are distributed across the loop may thus matter for its function, without implying a general advantage of low cooperativity.

\subsection{What can we learn from minimal clock models?}

A minimal oscillator model can be built with different questions in mind. The Goodwin model~\cite{Goodwin1965}, for instance, provides a framework for examining the conditions under which negative feedback and nonlinear kinetics can generate sustained oscillations. With the repressilator, Elowitz and Leibler~\cite{Elowitz2000} put the idea of generating oscillations from a small genetic circuit to an experimental test. A different approach is taken by Forger \textit{et al.}~\cite{Forger1999}, whose phenomenological model describes the responses of the human circadian pacemaker to light without specifying its molecular reactions.

Minimal models are also useful for comparing oscillators that share certain properties. Ananthasubramaniam \textit{et al.}~\cite{Ananthasubramaniam2020} examined the reentrainment and seasonal phase shifts of families of Goodwin oscillators constrained in intrinsic period and phase response curve range. This led to the identification of an amplitude-dependent change in period as a mechanism for rapid reentrainment. Comparing a family of models rather than a single fit thus brings out dynamical properties that are not prescribed by the constraints.

The choice of parameters in our model serves a different purpose. Within a molecular loop inspired by the \textit{Ostreococcus} clock, cooperativity and degradation saturation can be varied independently in the equations. The Hopf threshold, the nature of the bifurcation, and the first departure from a sinusoidal waveform can all be obtained analytically. Far from the threshold, we can ask how the relationships between clock functions change when the two nonlinearities are varied in different ways. Holding the declining fraction constant leads to a different relationship between functions from that found at fixed cooperativity (Fig.~\ref{fig:fixedR}), while better agreement with the reconstructed waveforms does not ensure better performance (Fig.~\ref{fig:biology}). The two parameters thus give these functional comparisons a kinetic interpretation within a single molecular architecture.

\section{Conclusion}\label{sec:conclusion}
Within the same molecular regulatory loop, the trade-off between tolerance to frequency mismatch and temperature compensation at fixed cooperativity gives way to a joint deterioration of performance as cooperativity increases along a contour of fixed declining fraction. Similar waveforms can be associated with different levels of performance, and closer agreement with reference waveforms does not imply improved clock function. The kinetic origin of nonlinearity thus provides functional information beyond that contained in the waveform descriptors.

\appendix
\section{Local stability and the Hopf bifurcation}\label{app:hopf}
\subsection{Instability threshold}
Let $U=(x,y,z,w)^\top$ denote the state vector, $\mathcal S_i$ and $\mathcal D_i$ the synthesis and degradation fluxes of the $i$th species, and $\mathcal S$ and $\mathcal D$ the corresponding vectors. The fluxes are nonnegative on the concentration domain and positive in its interior. Write $f(U)=\mathcal S(U)-\mathcal D(U)$ and $J(U)=D_Uf(U)$, with $J_*=J(U_*)$ and $I=I_4$. For $h>0$, set $d=h/(1+h)^2$. The Jacobian at $U_*=(1,1,1,1)^\top$ is
\begin{equation}
 J_*=-d I+\frac{h}{1+h}\begin{pmatrix}
 0&0&0&-n/2\\1&0&0&0\\0&n/2&0&0\\0&0&1&0
 \end{pmatrix}.
\end{equation}
Its characteristic polynomial is $(\lambda+d)^4+\frac{h^4n^2}{4(1+h)^4}$. The real part of the dominant pair vanishes at the threshold given by Eq.~\eqref{eq:hopf}. At the threshold $n=4/(1+h)^2$, with $h>0$, the other pair of eigenvalues remains stable, and the eigenvalues cross transversely at fixed $n$ provided the threshold is strictly positive.
\subsection{Nature of the bifurcation}
The nature of the Hopf bifurcation is determined by the first Lyapunov coefficient $l_1$. With $u=U-U_*$, we expand the vector field as
\begin{equation*}
 f(U_*+u)=J_*u+\tfrac12 B(u,u)+\tfrac16 C(u,u,u)+O(\|u\|^4),
\end{equation*}
where $B=D^2 f(U_*)$ and $C=D^3 f(U_*)$ are the symmetric derivative tensors. Along the Hopf threshold, let $b=1+h$, $n=4/b^2$, and $\omega=d=h/b^2$. The right eigenvector corresponding to $+\mathrm i\omega$ is $v=(1,b(1-\mathrm i)/2,-\mathrm i,-b(1+\mathrm i)/2)^\top$. The left eigenvector satisfies $\ell J_*=\mathrm i\omega\ell$ and is defined by $\ell_j=1/(4v_j)$, so that $\ell v=1$; $\ell$ is a complex covector and the product involves no conjugation. Up to permutations of the input indices, the only nonzero coefficients of the symmetric tensors $B$ and $C$ are
\begin{align}
 B_{i,ii}&=2h^2/b^3, & C_{i,iii}&=-6h^3/b^4,\\
 B_{1,44}&=\frac{hn}{2b}, & B_{3,22}&=-\frac{hn}{2b},\\
 C_{1,444}&=-\frac{hn(4-n^2)}{4b},\\
 C_{3,222}&=\frac{hn(4-n^2)}{4b}.
\end{align}
Eliminating the quadratic terms gives the standard complex coefficient in the Hopf normal form~\cite{Kuznetsov2006}, written with our bilinear pairing:
\begin{align}
 G_{21}={}&\ell\big[C(v,v,\bar v)
 -2B(v,J_*^{-1}B(v,\bar v))\notag\\
 &+B(\bar v,(2\mathrm i\omega I-J_*)^{-1}B(v,v))\big].
\end{align}
Substituting the tensors and eigenvectors evaluated at the threshold, we find
\begin{align}
 G_{21}&=-\frac{hP_H(h)}{130b^4}-\mathrm i\frac{hQ_H(h)}{390b^4},\\
 P_H(h)&=67h^4+123h^3+188h^2-137h+241,\\
 Q_H(h)&=134h^4+415h^3+623h^2-27h+755.
\end{align}
In reduced time $\tau$, the complex normal-form coordinate $\zeta$ then obeys, near the threshold at fixed $n$,
\begin{equation*}
 \begin{split}
 \dot\zeta={}&[\sigma+\mathrm i\omega(\mu)]\zeta
 +\tfrac12 G_{21}\zeta|\zeta|^2\\
 &+O(|\zeta|^5+|\mu||\zeta|^3),
 \end{split}
\end{equation*}
where $\sigma$ is the real part of the critical eigenvalue pair, $\omega(0)=\omega_H$ is its angular frequency at the threshold, and $G_{21}$ is evaluated there. In this normalization, the first Lyapunov coefficient follows directly from the real part of $G_{21}$:
\begin{equation}
 l_1=\frac{\Re G_{21}}{2\omega}=-\frac{P_H(h)}{260b^2}.
\end{equation}
The quadratic polynomial $188h^2-137h+241$ is strictly positive, as are the higher-order terms in $P_H$ for $h>0$. Hence $l_1<0$, and the bifurcation is supercritical. The case $h=0$ is singular in the units of the model and lies outside this calculation. At fixed $n$, the derivative of the real part of the critical pair with respect to $h$, evaluated at the threshold, is $h/b^3>0$. The small-amplitude limit cycle therefore emerges on the side where the fixed point is unstable. The sign of $l_1$ gives no global information about the persistence of the cycle far from the bifurcation. The expression for $G_{21}$ was checked numerically by solving the two complex linear systems at 61 points along the threshold.
\section{Phase reduction and temperature sensitivities}\label{app:phase}
\subsection{Response to light and entrainment}
Along the free-running cycle $U(\tau)$ of period $T_0$, the adjoint vector $q$ satisfies
\begin{align}
 \dot q&=-J(U)^\top q,\qquad q(T_0)=q(0),\\
 q\cdot(\mathcal S-\mathcal D)&=1.
\end{align}
The normalization corresponds to a temporal phase in units of $\tau$. Phase measured in cycles is $\phi=\tau/T_0$ along the unperturbed orbit. We also write $U(\phi)$ and $q(\phi)$ for the profiles evaluated at $\tau=T_0\phi$, with $\phi$ modulo 1. The perturbation due to light gives, to first order, $\dot\phi=[1+\epsilon L A_L(\phi)]/T_0$, where $A_L(\phi)=q_2(\phi)\mathcal D_2(U(\phi))$. Integrating over the fraction $D$ of the external cycle spent in light yields the interaction function~\cite{Pfeuty2011}
\begin{equation}
 \Gamma_D(\phi)=\int_0^D A_L(\phi+s)\,\mathrm ds,
 \label{eq:interaction}
\end{equation}
where $\phi$ is the phase at dawn.
Near resonance, the phase at successive dawns satisfies
\begin{equation*}
 \begin{split}
 \phi_{j+1}={}&\phi_j-\eta+\epsilon\Gamma_D(\phi_j)\\
 &+O(\eta^2+\epsilon\eta+\epsilon^2)\pmod 1.
 \end{split}
\end{equation*}
To first order, entrainment corresponds to a root of $\eta=\epsilon\Gamma_D(\phi)$. A nondegenerate descending root is attractive for sufficiently small perturbations. The extrema of $\epsilon\Gamma_D$ delimit the entrainment range in the phase approximation; the endpoints alone do not establish strict attraction.

The adjoint is initialized with the left eigenvector of the monodromy matrix associated with the neutral multiplier and is then integrated backward. At each of the 2048 segments, the state is reset onto the cycle computed by forward integration, and the adjoint is renormalized using $q\cdot f$. The errors $\|q(0)-q(T_0)\|_\infty/(1+\|q(T_0)\|_\infty)$ and the maximum of $|q\cdot f-1|$ before each correction must both remain below $10^{-3}$. The integral of $\Gamma_D$ is evaluated by periodic trapezoidal quadrature with linear interpolation on the last segment. To first order, the change in relative phase between successive dawns is $\epsilon\Gamma_D(\phi)-\eta$. We also obtain $\Gamma_D'(\phi)=A_L(\phi+D)-A_L(\phi)$. The mean contribution of the interaction function is $D\int_0^1 A_L(s)\,\mathrm ds$ and does not contribute to its derivative.

\subsection{Frequency sensitivities and temperature compensation}

When all synthesis fluxes are multiplied by a factor $a$, we define the sensitivity of the free-running frequency $\nu=1/P$ (at fixed physical time normalization) as
\begin{equation}
 \alpha=\left.\frac{\partial\ln\nu}{\partial\ln a}\right|_{a=1}.
 \label{eq:alpha}
\end{equation}
Projecting the perturbation onto the adjoint gives
\begin{equation}
 \alpha=\frac1{T_0}\int_0^{T_0}q(\tau)\cdot\mathcal S(U(\tau))\,\mathrm d\tau.
\end{equation}
It follows from $q\cdot(\mathcal S-\mathcal D)=1$ that the corresponding sensitivity to degradation is $1-\alpha$. With the Arrhenius factors in Eq.~\eqref{eq:arrhenius}, we have $Q_s=Q_d^r$ and $a=Q_d^{r-1}$. Factoring out the overall rate multiplier $Q_d$ then yields the temperature sensitivity at the nominal temperature:
\begin{equation}
 \left.\frac{\mathrm d\ln\nu}{\mathrm d\ln Q_d}\right|_{Q_d=1}
 =1+(r-1)\alpha.
 \label{eq:compensation}
\end{equation}
A vanishing slope at the nominal temperature is not sufficient for good compensation over a finite temperature interval, since the sensitivity itself varies with temperature and the cycle must persist throughout the interval.

The individual frequency sensitivities to multiplicative changes in the synthesis and degradation fluxes are, respectively,
\begin{align}
 s_i&=\frac{1}{T_0}\int_0^{T_0}q_i\mathcal S_i\,\mathrm d\tau,\\
 d_i^{(\nu)}&=-\frac{1}{T_0}\int_0^{T_0}q_i\mathcal D_i\,\mathrm d\tau.
\end{align}
By normalization, $\sum_{i=1}^{4}(s_i+d_i^{(\nu)})=1$ exactly, and $\alpha=\sum_{i=1}^{4}s_i$. For the 110 symmetric cycles, the aggregate sensitivity $\alpha$ agrees with centered finite differences (step $10^{-4}$ in $\ln a$) to within $1.68\,10^{-7}$, and the sum of the eight sensitivities differs from unity by at most $1.4\,10^{-14}$. An example of the adjoint is shown in Fig.~\ref{fig:adjointdetail}A, while panel B shows how the eight contributions to frequency sensitivity vary with degradation saturation.

To examine the dependence on temperature beyond the local slope, let $b_T=\ln Q_d$ and define $\alpha(u)=\mathrm d\ln\nu_{\rm red}/\mathrm du$ for the cycle of the vector field $e^u\mathcal S-\mathcal D$, with $u=(r-1)b_T$. Here $\nu_{\rm red}=1/T_{\rm red}(e^u)$, with $T_{\rm red}(a)$ the reduced period for $a\mathcal S-\mathcal D$. Factoring out the overall rate multiplier $Q_d$ gives the physical period
\begin{equation*}
 P(\vartheta)=\frac{24\,\mathrm h}{T_0}\,
 \frac{T_{\rm red}(Q_d^{r-1})}{Q_d}.
\end{equation*} Provided that the family of cycles is sufficiently smooth near the nominal regime,
\begin{align}
 \ln[P/(24\,\mathrm h)]={}&-[1+(r-1)\alpha(0)]b_T\notag\\
 &-\tfrac12(r-1)^2\alpha'(0)b_T^2+O(b_T^3).
\end{align}
The quadratic term already shows why a vanishing local slope does not guarantee temperature compensation over a finite interval. The error $E_T$ is evaluated directly from the cycles, without truncating this expansion.
\section{Numerical protocols}\label{app:numerics}
The computations use GNU Fortran 14.2.0, DOP853, MINPACK HYBRJ1 and BLAS/LAPACK; Python is used for orchestration and figures.

\subsection{Computation and stability of free-running cycles}
The cycles are computed by a shooting method with a phase condition. The unknowns are the four initial concentrations and the period, expressed logarithmically to preserve positivity. The equations and their variational system are integrated using an eighth-order Runge--Kutta method (DOP853). We require a relative cycle closure error below $10^{-7}$, one multiplier within $2\,10^{-4}$ of unity, and all three transverse multipliers to have modulus less than 1. The profiles and adjoints are sampled at 2048 equally spaced phases.

More specifically, let $F_T$ be the autonomous flow, $Y=F_T(U_0)$, and $X$ the positive initial guess. We solve for $\xi=\ln U_0$ and $\beta=\ln T$ (componentwise). The system solved by MINPACK (HYBRJ1) is
\begin{align}
 \ln Y-\ln U_0&=0,\\
 p\cdot[(U_0-X)/s]&=0,
\end{align}
with $s_i=1+X_i$ and $p=(s\odot f(X))/\|s\odot f(X)\|_2$; $\odot$ denotes componentwise multiplication, and divisions are componentwise. The variational matrix satisfies $\dot\Phi=J(U)\Phi$, $\Phi(0)=I_4$, with monodromy matrix $\Phi(T)$. The Jacobian of the shooting equations has blocks
\begin{align*}
 H_{11}&=\operatorname{diag}(1/Y)\Phi(T)\operatorname{diag}(U_0)-I_4,\\
 H_{12}&=T f(Y)/Y,\\
 H_{21}&=p^\top\operatorname{diag}(U_0/s),\qquad H_{22}=0.
\end{align*}
The closure error is measured by $\max_i |Y_i-U_{0,i}|/(1+U_{0,i})$. We require the largest peak-to-peak amplitude among the four species to be at least $10^{-5}$. We also require $|\widehat{\mathcal W}-1|\leq0.2$, where $\widehat{\mathcal W}$ is the absolute sum of successive angular increments reduced to $[-\pi,\pi)$, divided by $2\pi$, in the $(x,y)$ projection about the current autonomous fixed point, including the closing increment. The relative and absolute DOP853 tolerances are $2\,10^{-10}$ and $2\,10^{-12}$, respectively. The multipliers are computed using LAPACK. These amplitude and winding tests help exclude fixed points and multiple traversals; they are not a proof of primitivity of the period.

\subsection{Entrainment ranges}
With the light cycle set to 24 h, an oscillator of intrinsic free-running period $T_i=(24\,\mathrm h)(1+\eta)$ evolves for a total of $T_0/(1+\eta)$ in rescaled time over one day. For a fraction $D$ spent in light, we first integrate the daytime equations over $DT_0/(1+\eta)$ and then the nighttime equations over $(1-D)T_0/(1+\eta)$. The resulting daily map takes the state at dawn to the state at the following dawn. A stable entrained state is an attracting fixed point of the map corresponding to one complete oscillation per day. Numerically, we require a relative closure error below $2\,10^{-7}$, a maximum eigenvalue modulus of the linearized map below $1-10^{-7}$, and $|\widehat{\mathcal W}-1|\leq0.2$. We follow solutions in both directions of variation of $\eta$ to estimate the boundaries of the entrainment ranges. The resulting limits depend on the continuation and on which branches are found.

For each day length $(24\,\mathrm h)D$, the union of intervals $[\ell_{Dj},r_{Dj}]$ gives the mismatch range reconstructed from the stable branches identified numerically. The endpoints are numerical estimates, not guarantees of strict attraction at the boundaries. Intersecting these ranges gives the range common to all tested photoperiods:
\begin{equation}
 \mathcal I=\bigcap_D\bigcup_j[\ell_{Dj},r_{Dj}].
\end{equation}
If $[\ell_j,r_j]$ denote its connected components, the width in hours of intrinsic free-running period is
\begin{equation}
 W_i=(24\,\mathrm h)\sum_j(r_j-\ell_j).
 \label{eq:internalwidth}
\end{equation}
The width excludes gaps between components. The centered margin, expressed as a percentage of 24 h, is
\begin{equation}
 M=100\min(-\ell_0,r_0),\label{eq:margin}
\end{equation}

when $0\in\mathcal I$; equivalently, $M$ is 100 times the largest $m\geq0$ such that $[-m,m]\subset\mathcal I$. Here $[\ell_0,r_0]$ is the component of $\mathcal I$ containing $\eta=0$; $M=0$ if the reconstruction succeeds but none of the components found contains resonance.

Both methods consider day lengths from 8 to 16 h ($D\in[1/3,2/3]$), with 41 equally spaced day lengths for phase reduction (in steps of 0.2 h) and nine integer-hour day lengths for the full ODEs. For the 71 regimes studied with the ODEs, using 17 day lengths spaced by 0.5 h changes the widths by at most 0.00682 h and the margins by at most 0.00156 percentage points. The figures show the results for the nine integer-hour day lengths.

We use 24 phases to find the main branch; the search for additional branches uses five mismatches, eight phases, and continuation in both directions of day length. The continuation bounds for $\eta$ are $[-0.65,0.9]$ and the initial step size is 0.005, with a maximum of 0.015; the step size is halved in case of failure down to $1.5\,10^{-4}$. Checks with tighter tolerances and branch seeds obtained under LD 12:12 are used to recover missing branches without prescribing their endpoints.

A denser targeted branch search recovered an additional width of 0.514 h for $n=2,h=4$ without changing the centered margin. These checks do not establish completeness of the branch search or exact bifurcation locations.

The 49 symmetric regimes computed with the ODEs in Fig.~\ref{fig:functions} are a subset of the 110 regimes used for the phase-based and thermal curves. Including the exact fit gives 50 symmetric regimes; 15 additional points at fixed $\mathcal R$ and six at fixed $\mu$ bring the total to 71 distinct regimes. The asymmetric cases in Table~\ref{tab:pairs} are checked along a followed branch, rather than over an exhaustive union of branches.

\subsection{Temperature compensation}
For panel D of Fig.~\ref{fig:functions}, we define the thermal error as
\begin{equation}
 E_T=100\max_{\vartheta\in\{15,15.5,\ldots,25\}}\left|\frac{P(\vartheta)}{24\,\mathrm h}-1\right|.\label{eq:thermalerror}
\end{equation}
where $\vartheta$ is the temperature in degrees Celsius and $P(\vartheta)$ is the physical free-running period defined in Appendix~\ref{app:phase}, with $P(20)=24\,\mathrm h$. To evaluate the thermal error, the cycles are continued from $20\,^{\circ}\mathrm C$ in both directions of temperature variation, with the nominal timescale held fixed. The cycles must be attracting and have a single winding; failure of the shooting method is not taken to imply disappearance of the cycle. Long-time integration and a search for a stable equilibrium complement the continuation. The error in Eq.~\eqref{eq:thermalerror} is evaluated on the temperature grid rather than as a certified maximum over the entire interval. The checks of kinetic asymmetries use a temperature grid with steps of $1\,^{\circ}\mathrm C$ and a coarser saturation grid.

For thermal continuation, we first use an initial guess shifted by the displacement of the fixed point; if shooting fails, we use the previous guess instead. Convergence to an equilibrium is recorded only after integration has brought the state within a relative distance of $3\,10^{-6}$ of a linearly attracting equilibrium. A recovery procedure based on integration and refinement of the section return allows us to confirm cycles that were not initially resolved. If an attracting single-winding cycle is missing at any temperature, $E_T$ is left undefined. The four counterexamples in Appendix~\ref{app:bio} are also checked in steps of $0.5\,^{\circ}\mathrm C$.

For $r=1.4$, the sampled minima of $E_T$ occur at $h=2.35$, $1.575$, $1.505$, and $1.35$ for $n=1,2,3,4$, respectively. These need not coincide with a vanishing local slope in Eq.~\eqref{eq:compensation}. For $n=2$, we compared the phase-reduction estimate of the entrainment margin at the sampled thermal minimum and at $h=4$ along 31 paths through parameter space (including the symmetric model and moderate asymmetries) for $r=1.3,1.4,1.5$. In all 93 comparisons based on the 41 photoperiods, the margin is wider and compensation poorer at $h=4$. Targeted branch computations with the full equations support the same trend.

\subsection{Local relaxation and return after a shift in dawn}\label{app:reset}
Let $\mathcal P$ denote the daily map from the state at one dawn to the next. At $T_i=24$ h and $D=1/2$, the stable entrained state is a fixed point $U_e$ of the map. For a small displacement from $U_e$, if $\rho_{\mathcal P}$ is the largest modulus of the multipliers of the linearized map, the asymptotic relaxation time in days is
\begin{equation}
 \tau_{\mathcal P}=-\frac{1}{\ln\rho_{\mathcal P}}.\label{eq:localreturn}
\end{equation}
Unlike transverse relaxation of the free-running cycle, this timescale includes both amplitude and phase modes under forcing. The 49 symmetric regimes in panel C all have a stable entrained state at resonance.

For the autonomous cycle at its nominal period of 24 h, the transverse relaxation time is $-1/\ln\rho_\perp$ in days, where $\rho_\perp$ is the largest modulus of the three nonneutral multipliers. Values below $10^{-12}$ are not converted into precise times. At resonance, we use a descending root $\phi_s$ of $\Gamma_D$ satisfying $\Gamma_D(\phi_s)=0$ and $\Gamma_D'(\phi_s)<0$. If several such roots exist, we select the one closest in circular phase to the sampled point on the free cycle nearest to $U_e$ in the Euclidean norm scaled by the free-cycle peak-to-peak amplitudes (with floor $10^{-12}$). The roots and slopes are estimated by linear interpolation on the 2048-point phase grid. The linearized averaged phase equation gives the timescale $-1/[\epsilon\Gamma_D'(\phi_s)]$ in days, distinct from the time in Eq.~\eqref{eq:localreturn} obtained from the full map. Close to the Hopf threshold, transverse relaxation can be slow and the phase approximation less reliable.

For a shift $\delta$ in dawn (negative for an advance), the initial state is that of the previous entrained orbit at temporal phase $\delta/(24\,\mathrm h)$ modulo 1. We then apply the new LD 12:12 schedule. If $U_j$ is the state at the $j$th dawn under the new schedule, we use $d_j=d(U_j,U_e)$, with $U_e=U^e(0)$ and
\begin{equation}
 d(V,W)=\max_i\frac{|V_i-W_i|}{\max(10^{-12},a_i)},
\end{equation}
where $a_i=\max_t U_i^e(t)-\min_t U_i^e(t)$ is the peak-to-peak amplitude of species $i$, evaluated on 2048 points of the nominal entrained orbit. For an observation window of $J_{\rm obs}$ days, the return day is
\begin{equation*}
 \begin{split}
 j_{\rm ret}=\min\{j:&\,1\leq j\leq J_{\rm obs}-2,\\
 &d_k\leq0.05\ \forall k=j,\ldots,J_{\rm obs}\}.
\end{split}
\end{equation*}
If the set is empty, no return is observed; integration failures are recorded separately.

If no return is observed, identifying another stable branch requires a stable fixed point of the map with the appropriate winding, a distance $d$ to the terminal state below $10^{-4}$, and a distance $d$ from the nominal branch greater than 0.05. No other branch was confirmed by this criterion. Figure~\ref{fig:resetdetail} shows the two relaxation times (A,B) and two examples of recovery after a shift in dawn (C,D). All 48 repeated perturbation trials with tenfold tighter integration tolerances retained the same return classifications and days.

For the forced map, the monodromy matrix is the product of the nighttime and daytime variational matrices in that order, each computed over its own integration interval. The nominal initial guess is obtained from a descending root of the interaction function; other phases are tried as needed. Stability is assessed for all four modes of the map, without excluding a neutral mode. The multiplier $1+\epsilon\Gamma_D'$ of an Euler discretization of the phase equation is neither the exact multiplier of the map nor the multiplier $\exp(\epsilon\Gamma_D')$ of the linearized averaged phase equation.

As a check, we also compute the first passage below 10\,\% of the initial distance, using the Euclidean norm of the differences divided by $1+U_{e,i}$; this alternative criterion is not used in panel C of Fig.~\ref{fig:functions}. The 49 regimes at $\epsilon=0.05$ give 196 trials; the targeted trials at $\epsilon=0.10$ use an observation window of 500 days. Censored outcomes are recorded separately from all observed return times. The frequencies of return describe the sampled grid, rather than a biological probability distribution.

For a shift $\delta$, the initial drift predicted by phase reduction at resonance, in hours per day, is $(24\,\mathrm h)\epsilon\Gamma_{1/2}((\phi_s+\delta/(24\,\mathrm h))\bmod 1)$ per day. For $n=2$ and $h=4$, this gives a very small predicted initial phase drift of $+4.6\,10^{-5}$ h/day after an advance of two hours, compared with approximately $-1.22$ h/day after a delay of the same duration. The eventual fate of the trajectory cannot be inferred from phase reduction; no other stable branch was confirmed. For $h=6$ and $\epsilon=0.10$, nine of the twelve targeted trials ($n=2,3,4$) do not return within 500 days.
\section{Temporal asymmetry of the free-running cycle}\label{app:morph}
\subsection{Expansion near the Hopf bifurcation}
To determine the sign of the asymmetry in the CCA1 protein waveform, we write its profile as
\begin{equation}
 \begin{split}
 w={}&\bar w+A\cos\theta\\
 &+A^2(B_2\cos2\theta+C_2\sin2\theta)+O(A^3),
 \end{split}
\end{equation}
where $\bar w$ is the cycle mean, $A>0$ is the amplitude of the fundamental, and $\theta=2\pi\tau/T+\theta_{\rm ref}$ modulo $2\pi$ is the uniform angle with origin chosen to make the fundamental real and positive. The extrema occur at $\theta_{\max}=2AC_2+O(A^2)$ and $\theta_{\min}=\pi-2AC_2+O(A^2)$. Measuring the time from the maximum to the next minimum gives
\begin{equation}
 \mathcal R=\frac12-\frac{2AC_2}{\pi}+O(A^2).
\end{equation}
The sign would be reversed if we measured the rising part of the cycle instead.

Let $H=h_H>0$, $b=1+H$, $\omega_H=H/b^2$, and $n_H=4/b^2$. We use the right eigenvector $v$ and tensor $B$ from Appendix~\ref{app:hopf}, evaluated at the threshold. In terms of the complex normal-form coordinate $\zeta=\varrho e^{\mathrm i\theta_0}$ of Appendix~\ref{app:hopf}, the displacement on the center manifold at the threshold is
\begin{equation*}
 \begin{split}
 u={}&\zeta v+\bar\zeta\bar v
 +\tfrac12(v_{20}\zeta^2+\bar v_{20}\bar\zeta^2)\\
 &+v_{11}|\zeta|^2+O(|\zeta|^3),
 \end{split}
\end{equation*}
with $v_{11}=-J_*^{-1}B(v,\bar v)$ contributing only to the mean at this order. The second harmonic is $\Re(v_{20}\zeta^2)$, where
\begin{align}
 v_{20}&=(2\mathrm i\omega_H I-J_*)^{-1}B(v,v),\\
 \Im\left[(v_{20})_4\frac{\bar v_4}{v_4}\right]
 &=-\frac{2}{195}(55H^2+88H+6).
\end{align}
The angle that brings the fundamental into cosine form is $\theta=\theta_0+\arg v_4$. Thus $A=2\varrho|v_4|$ and $A^2 C_2=-\varrho^2\Im[(v_{20})_4\bar v_4/v_4]$.
At fixed $n$, $\sigma=\omega_H\mu/8+O(\mu^2)$. The radial equilibrium of the normal form gives
\begin{align}
 \varrho^2&=-2\sigma/\Re G_{21}+O(\mu^2)\\
 &=\frac{130b^2}{4P_H(H)}\mu+O(\mu^2).
\end{align}
Combining these expressions yields the coefficient in Eq.~\eqref{eq:Rhopf},
\begin{equation}
 K(H)=-\frac{\sqrt{260}(55H^2+88H+6)}{195\pi\sqrt{P_H(H)}}.
\end{equation}
The polynomial $P_H$ is positive (Appendix~\ref{app:hopf}), so $K$ is negative. For $n=1,2,3$ and in the limit $n=4$, its values are $-0.178634$, $-0.090602$, $-0.036743$, and $-0.010173$, respectively. At $n=4$, the point $H=0$ is singular; the limiting coefficient is obtained by factoring the overall multiplier $h$ out of the vector field and does not describe a cycle at $h=0$. At $\mu=10^{-3}$, numerical values of $(\mathcal R-1/2)/\sqrt\mu$ differ from the analytical coefficients by less than $0.261\,\%$ for the four integer-valued cooperativities.

For a value $\mathcal R_0<1/2$ close to $1/2$, the position of the contour on the branch near the threshold can be estimated as
\begin{equation}
 h(n)\simeq\sqrt{\frac{4+[(\mathcal R_0-1/2)/K(h_H)]^2}{n}}-1.
\end{equation}
The inversion is valid only for $\mu\ll1$ and when the sign of $\mathcal R_0-1/2$ is consistent with that of $K$. Figure~\ref{fig:morphmap}A compares the local expansion with the numerical cycles.

\subsection{Strong-saturation limit}
\label{app:strongsat}

At the other end of the oscillatory regime, the limit $h\to\infty$ at fixed cooperativity $n$ gives insight into the nature of the relaxation oscillations. For strictly positive concentrations, the vector field in Eq.~\eqref{eq:autonomous} approaches
\begin{equation}
 \mathbf{F}_{\infty}=
 \begin{pmatrix}
  2/(1+w^n)-1\\
  x-1\\
  2y^n/(1+y^n)-1\\
  z-1
 \end{pmatrix}.
\end{equation}
We define a formal singular-limit model by replacing the corresponding component at a boundary $U_i=0$ by $\max(0,F_{\infty,i})$. This is an effective projected dynamics rather than a pointwise limit of the smooth vector field on the boundary, where the original degradation flux vanishes for every finite $h$. The projection reflects the rapid establishment of a balance between production and degradation at low concentrations. Indeed, for a locally fixed production flux $0\leq p<1$, the local equilibrium concentration is of order $p/[h(1-p)]$, and the associated relaxation rate is of order $h(1-p)^2$. The approximation ceases to be uniform near $p=1$, as the species leaves the boundary.

A cycle of the projected system is constructed by joining the solutions on the different faces of the domain. Taking the downward crossing at $(x,y,z,w)=(0,0,0,1)$ as the time origin, the first stages can be obtained explicitly:
\begin{equation}
 w=1-\tau,\qquad
 x=\int_0^\tau
 \left[\frac{2}{1+(1-s)^n}-1\right]\mathrm{d}s,
 \quad 0\leq\tau\leq1,
\end{equation}
while $y$ and $z$ remain zero. Concentrations start to increase in succession as their production fluxes exceed their maximal degradation rates. The remainder of the cycle is obtained by integration between successive events at which a trajectory reaches or leaves the boundary.

The archived projected trajectory for $n=2$ illustrates an extended interval during which the first three concentrations are simultaneously zero and the concentration of CCA1 protein decreases linearly (see the archived projected trajectories and switching times in the computational repository). The original event integration tolerances are not documented; the projected trajectory is used as a qualitative illustration.

During this part of the cycle, $\dot w=-1$. If the production fluxes of the depleted species remain strictly below their respective thresholds for long enough that nearby trajectories reach the same faces before the downward crossing of $w=1$, all such trajectories return to the same state $(0,0,0,1)$ at the section. The local transverse return map is then constant, illustrating finite-time transverse attraction in the projected model. Along the interior of this boundary segment, the temporal phase advances as $w$ decreases at unit speed, so its tangential derivative with respect to $w$ is $-1$. This does not by itself determine the transverse components of a phase gradient.

In the projected model, successive depletion of molecular species provides a mechanism for relaxation. It gives an interpretation of the large temporal asymmetry and rapid transverse relaxation observed in strongly saturated smooth cycles, but does not imply finite-time attraction for the smooth system at finite $h$. Convergence of the smooth cycles and their adjoints to those of the projected system is not established here.

\subsection{Limit cycles and contours}
The main continuation was performed for 31 values of $n$ between 1 and 4, with a finer grid near the Hopf threshold and extending to $h=6$. For the 926 cycles on the grid, the maximum relative closure error is $9.73\,10^{-10}$ and the largest deviation of the neutral multiplier from 1 is $1.61\,10^{-8}$. All three transverse multipliers have modulus less than 1. The extrema of $w$ are located from changes in the sign of $\dot w$ on the 2048 points of the cycle and then refined by DOP853 integration and bisection. A single maximum and a single minimum were resolved on each of these cycles and on the 110 reference cycles; the largest derivative residual at the refined extrema is $8.01\,10^{-13}$. The extension of Fig.~\ref{fig:continuum}B to $n<1$ for $h\leq5$ uses 386 additional cycles and 196 confirmed contour points, without extrapolation. For 40 cycles recomputed with tighter tolerances, the maximum difference in $\mathcal R$ is $2.32\,10^{-9}$ and the maximum relative period difference is $7.77\,10^{-12}$.

Panel B of Fig.~\ref{fig:morphmap} shows how the declining fraction passes through a minimum before increasing at high saturation. The sampled minima of $\mathcal R$ are 0.3911, 0.4164, 0.4361, and 0.4501 for $n=1,2,3,4$; by $h=6$, $\mathcal R$ reaches about 0.80--0.815. Values of $\mathcal R$ in the overlapping ranges of the two branches, strictly between the minimum and $1/2$, can occur at two levels of saturation. The reference value $\mathcal R_*>1/2$ lies on the increasing branch. The contours are computed by root finding (339 points, maximum residual $1.99\,10^{-9}$), rather than by interpolating the colored background in Fig.~\ref{fig:continuum}B. The contour $\mathcal R_*=0.5135627290117384$, which passes through the fit at $n=2,h=1.401721263$, is recovered at all 31 values of $n$. It differs from the contour $\mu_*=7.53653005$ through the same point: along the latter, $h=\sqrt{(4+\mu_*)/n}-1$.

For a species $i$, let $v_{ij}$ denote the $N=2048$ concentration samples after subtracting their mean, and let $a_i=\sum_{j=0}^{N-1}v_{ij}\exp(2\pi\mathrm{i} j/N)$. By Parseval's identity, the mean harmonic distortion used in the main text is
\begin{equation}
 d_{\mathrm{harm}}=\frac14\sum_{i=1}^{4}\left(1-\frac{2|a_i|^2}{N\sum_j v_{ij}^2}\right).
\end{equation}
To distinguish the effects of cooperativity and saturation, we hold $\mu=n(1+h)^2-4$ fixed. The ratio of growth rate to angular frequency of the unstable mode at the fixed point is then $\Re\lambda_+/\Im\lambda_+=1-2/\sqrt{4+\mu}$. At $\mu=4$, the mean relative power in the higher harmonics decreases from $11.2$ to $1.6\,\%$ as $n$ increases from 1 to 4 and $h$ decreases accordingly. Holding this ratio fixed determines neither the amplitude nor the transverse stability of the cycle. Over the sampled intervals, harmonic distortion increases with $h$ (Fig.~\ref{fig:morphmap}C), whereas at fixed $\mu$ it decreases with increasing $n$ (panel D).

The absolute concentration profiles along the reference contour are shown in Fig.~\ref{fig:absR}. Between $n=1$ and $4$, the mean harmonic distortion decreases from 17.54 to $15.06\,\%$, and some relative phases also change. In particular, rescaling the concentrations in Fig.~\ref{fig:continuum}D conceals the change in CCA1 amplitude.

Smooth cycles were resolved at some values of saturation above 6, but not throughout the range explored. We infer no asymptotic behavior of $\mathcal R$ from these computations.

\subsection{Comparison of functions along two contours}
The functional calculations in Fig.~\ref{fig:fixedR} use 16 points along the contour, including the exact fit at $n=2$; the maximum residual in $\mathcal R$ is $1.95\,10^{-9}$. We use the protocols in Appendix~\ref{app:numerics}, with day lengths from 8 to 16 h for entrainment. All 64 returns after finite perturbations were observed; the 16 control trials give the same return classifications and days (including four repeated trials at the exact fit). All 21 thermal cycles are confirmed at each point.

Figure~\ref{fig:fixedmu} compares clock functions when either $\mathcal R$ or $\mu$ is held constant. At $\mu=\mu_*$, the declining fraction decreases from 56.0 to $46.0\,\%$ from $n=1$ to 4. The width in hours of intrinsic free-running period decreases from 2.231 to 0.743 h and the thermal error increases from 2.04 to $31.45\,\%$. Keeping $\mu$ fixed therefore also fails to preserve functional properties.

\subsection{Choice of coordinate for comparing clock functions}
The data in Fig.~\ref{fig:functions} can also be plotted against $\mathcal R$ (Fig.~\ref{fig:reparamR}). On the branches where $\mathcal R$ increases, we interpolate each observable at 101 values of the coordinate common to all four families and calculate the mean separation between the outermost curves. For the width in hours of intrinsic free-running period obtained from the full equations, this separation is 0.232, 0.924, 0.475, and 0.422 h when the coordinate is $h$, $\mu$, $\mathcal R$, or the harmonic distortion, respectively. For the thermal error, these separations are 10.343, 9.194, 8.529, and 6.909 percentage points. Several of the entrainment curves thus cluster more closely when plotted against saturation, whereas waveform descriptors partly bring the thermal curves together. The common intervals differ depending on the coordinate used, however, precluding a universal ranking of the variables. Censored returns after finite perturbations are excluded from this comparison.

\section{Kinetic asymmetries and waveform comparisons}\label{app:bio}
\subsection{Distance between waveforms}
For each species, we use the levels $U_{\min}+0.2(U_{\max}-U_{\min})$ and $U_{\min}+0.8(U_{\max}-U_{\min})$. The rising 20 and 80\,\% and falling 80 and 20\,\% crossing times are obtained by linear interpolation on the grid of 2048 phases, in hours on a 24-h cycle. The markers are ordered by species ($x,y,z,w$) and by these four crossings; $E_M$ is undefined unless all sixteen markers are uniquely resolved. If $m_i$ and $m_i^*$ are the crossing times in hours for the model and the reference, respectively, and $d_{24}(z)=((z+12)\bmod 24)-12$, the waveform error in minutes is
\begin{equation}
 E_M=60\min_{s\in[0,24)}\sqrt{\frac1{16}\sum_{i=1}^{16} d_{24}(m_i+s-m_i^*)^2}.
\end{equation}
For a given parameter set, the minimization in the definition of $E_M$ is carried out only over the common time shift, leaving the kinetics and amplitudes unchanged. The aligned profiles of the symmetric reference fit at $n=2$ are shown in Fig.~\ref{fig:referencefit}. The distance between two waveforms is evaluated in the same way, replacing the reference markers with those of the other oscillator.
In the archived computation, the circular differences were unwrapped successively around each of the sixteen offsets and then averaged; the candidate giving the smallest circular squared error was retained. To verify the global minimum, write $a_i=(m_i^*-m_i)\bmod 24$ and partition the circle at the $J$ distinct antipodes $(a_i+12)\bmod24$, denoted by $c_1<\cdots<c_J$, with $c_{J+1}=c_1+24$. On each interval the squared error is quadratic in the shift. With midpoint $b_j=(c_j+c_{j+1})/2$, its minimum is attained at
\begin{equation*}
 s_j=\operatorname{proj}_{[c_j,c_{j+1}]}
 \left(b_j+\tfrac1{16}\sum_i d_{24}(a_i-b_j)\right).
\end{equation*}
The projection is onto the closed interval. Comparing these candidates gives the global minimum. The original offset-based procedure was not guaranteed to find it in general; comparison with the interval-based minimization for the 798 archived marker vectors, A2, and the two pairs in Table~\ref{tab:pairs} confirms the waveform errors reported here. The maximum difference for the archived marker vectors is below $1.5\,10^{-13}$ min.

\subsection{Moderate kinetic variations}
To introduce kinetic asymmetries, we assign each species its own saturation coefficient $h_i$ and introduce a positive factor $k_i$ multiplying both synthesis and degradation fluxes in its equation. The Hill exponents for repression and activation are $n_R$ and $n_A$. In the units of the model, the fluxes become
\begin{align}
 \mathcal S_1&=\frac{2k_1h_1}{(1+h_1)(1+w^{n_R})},& \mathcal S_2&=\frac{k_2h_2}{1+h_2}x,\\
 \mathcal S_3&=\frac{2k_3h_3 y^{n_A}}{(1+h_3)(1+y^{n_A})},& \mathcal S_4&=\frac{k_4h_4}{1+h_4}z,\\
 \mathcal D_i&=k_i h_i U_i/(1+h_iU_i).
\end{align}
The nominal fixed point remains $U_*=(1,1,1,1)^\top$. For the checks at $n=2$, we apply factors $\exp(\xi_c b_i)$ to the parameter groups in Table~\ref{tab:asym}, where $b_i$ are the components of the direction $\mathbf b$ and $\xi_c=\pm\ln c_*$, $c_*\in\{1.1,1.2,1.3\}$. The geometric mean of the factors remains 1. The 31 paths comprise six contrasts for each of the five families and the symmetric family; coarser grids are used for the other cooperativities. These paths are not a random sample of parameter space.
\begin{table}[t]
\caption{Directions of moderate kinetic asymmetries. Parameters not listed retain their symmetric values.}\label{tab:asym}
\begin{ruledtabular}\begin{tabular}{lll}
Family & Parameters & $\mathbf b$\\\hline
RP & $k_i$ & $(1,-1,1,-1)/2$\\
TC & $k_i$ & $(1,1,-1,-1)/2$\\
MT & $k_i$ & $(3,-1,-1,-1)/4$\\
Sat. RP & $h_i$ & $(1,-1,1,-1)/2$\\
Hill & $(n_R,n_A)$ & $(1,-1)/2$
\end{tabular}\end{ruledtabular}
\end{table}
Table~\ref{tab:pairs} specifies the four cases considered in Sec.~\ref{sec:waveforms}. The branch margins for day lengths from 8 to 16 h are compared using the same protocol; the thermal errors correspond to the scenario $r=1.4$. The pairwise distances between temporal markers are 11.32 min (315/357) and 45.45 min (314/377). Both the asymmetry family and its signed contrast $\xi_c$ are given so that the four parameter sets can be reconstructed from Table~\ref{tab:asym}.
\begin{table}[t]
\caption{Paired counterexamples ($n=2$). The case identifiers refer to the input table of kinetic asymmetries in the computational corpus. The sign of $\xi_c/\ln(1.3)$ is given beside its family (Table~\ref{tab:asym}). $M$ is the margin of the branch followed with the ODEs, and $W_i$ its common width in hours of intrinsic free-running period. For 377, an alternative initial guess at positive mismatch allows a nondegenerate branch to be followed.}\label{tab:pairs}
\setlength{\tabcolsep}{4pt}
\begin{ruledtabular}\begin{tabular}{rlrrrr}
Case & Family, sign & $h$ & $E_T$ (\%) & $M$ (\%) & $W_i$ (h)\\\hline
315 & TC, $+$ & 1.8 & 6.08 & 1.76 & 1.55\\
357 & Sat. RP, $-$ & 2.0 & 12.90 & 1.74 & 1.60\\
314 & TC, $-$ & 1.8 & 11.68 & 1.71 & 1.55\\
377 & TC, $+$ & 2.25 & 12.44 & 1.93 & 1.72
\end{tabular}\end{ruledtabular}
\end{table}

\subsection{Effect of the TOC1 mRNA timescale}
In A2, only the right-hand side of the equation for $x$ in system~\eqref{eq:autonomous} is multiplied by $\kappa=25.3107944$, leaving the fixed point unchanged. Both parameter sets are kept throughout the functional comparisons. Their nominal periods are individually rescaled to 24 h. The normalized waveforms are compared with the reference profiles in Fig.~\ref{fig:bioextra}A--D. Panels E and F show the responses to temperature and the returns after a shift in the light schedule, using the same protocols as for the symmetric models. All four returns are observed in both cases, with a longest return time of 16 days for S2 and 17 for A2. For $r=1.4$, $E_T$ increases from $9.878$ to $12.282\,\%$; for $r=1.5$, it decreases from $11.502$ to $10.354\,\%$. The main-branch margin obtained with the ODEs is $0.64\,\%$ for A2, compared with $1.15\,\%$ for the main branch of the exact S2 fit. Margins for the main branch are not compared with margins obtained from a union of branches.

For any of the asymmetries in Table~\ref{tab:asym}, setting $d_i=k_i h_i/(1+h_i)^2$, the characteristic polynomial at the nominal fixed point is
\begin{equation}
 \prod_{i=1}^4(\lambda+d_i)+\frac{n_Rn_A}{4}\prod_{i=1}^4\frac{k_ih_i}{1+h_i}=0.
\end{equation}
In the particular case of A2, $k_1=\kappa$, $k_{2,3,4}=1$, $h_i=h$, and $n_R=n_A=n$. Writing $\lambda=\mathrm i d\chi$, with $d=h/(1+h)^2$, the imaginary and real parts give, in turn,
\begin{align}
 \chi^2&=\frac{3\kappa+1}{\kappa+3},\\
 (1+h_H)^4&=\frac{4[3(\kappa+1)\chi^2-\chi^4-\kappa]}{\kappa n^2}.
\end{align}
For $n=2$, the linear threshold is $h_H=0.414214$ for S2 and $0.637082$ for A2. The nominal period in rescaled time is 34.07682 and 26.58321, respectively. The factor multiplying the TOC1 mRNA equation refers to these reduced units, before each model is assigned its own physical time normalization. The factor $\kappa$ in A2 is much larger than the contrasts in Table~\ref{tab:asym}.

\section*{Data availability}
The source code, numerical data, figure-generation scripts and detailed numerical validation are provided in the associated computational repository. The repository URL and the DOI of the archived version will be supplied before publication.

\bibliography{bibliographie}
\clearpage
\setcounter{figure}{-1}
\renewcommand{\thefigure}{S\arabic{figure}}
\ifdefined\theHfigure
  \renewcommand{\theHfigure}{S\arabic{figure}}
\fi
\begin{figure*}[p]
\includegraphics[width=.90\textwidth]{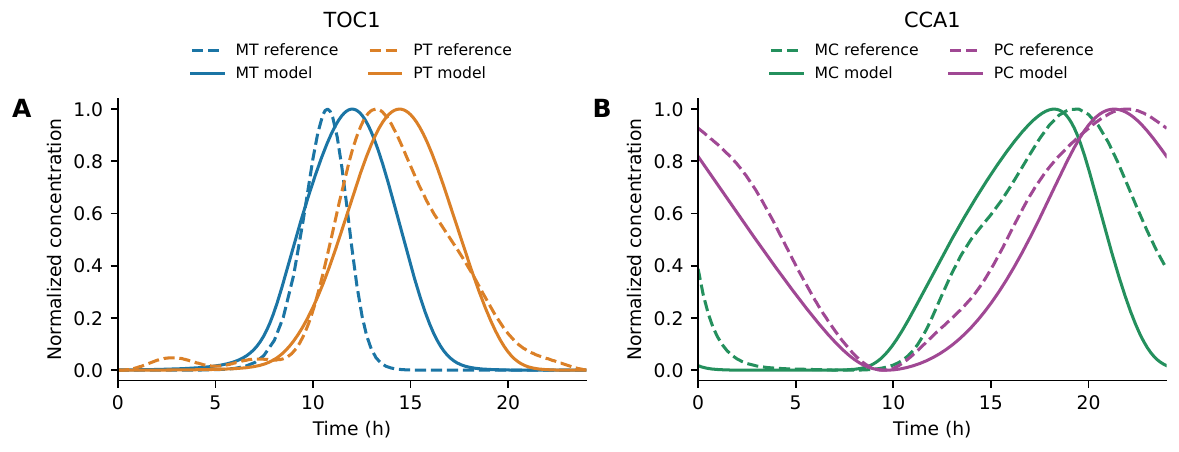}
\caption{Waveforms of the symmetric reference regime. (A,B) Normalized TOC1 and CCA1 mRNA and protein profiles for the symmetric model at $n=2$, $h=1.40172$ (solid lines), and profiles reconstructed by Morant \textit{et al.}~\cite{Morant2010} (dashed lines), with the common time shift minimizing $E_M$. All periods are rescaled to 24 h.}\label{fig:referencefit}
\end{figure*}
\begin{figure*}[p]
\includegraphics[width=.90\textwidth]{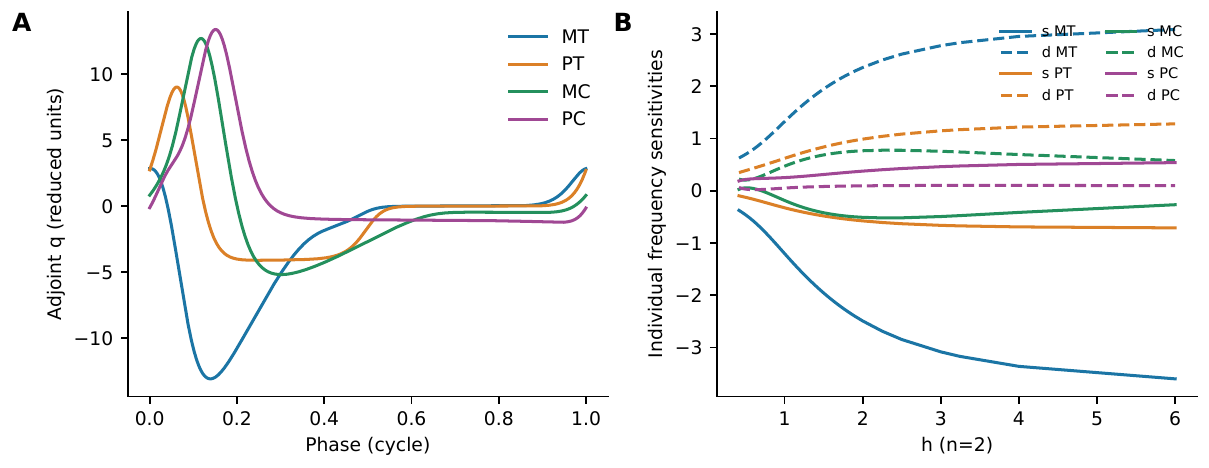}
\caption{Adjoint of the free-running cycle and individual frequency sensitivities. (A) Components of $q$ at $n=2,h=1.4$, normalized by $q\cdot f=1$. The phase origin is that of the numerical cycle. (B) Individual logarithmic sensitivities to synthesis (solid lines) and degradation (dashed lines) at $n=2$. The sum $\sum_{i=1}^{4}(s_i+d_i^{(\nu)})$ is 1.}\label{fig:adjointdetail}
\end{figure*}
\begin{figure*}[p]
\includegraphics[width=.90\textwidth]{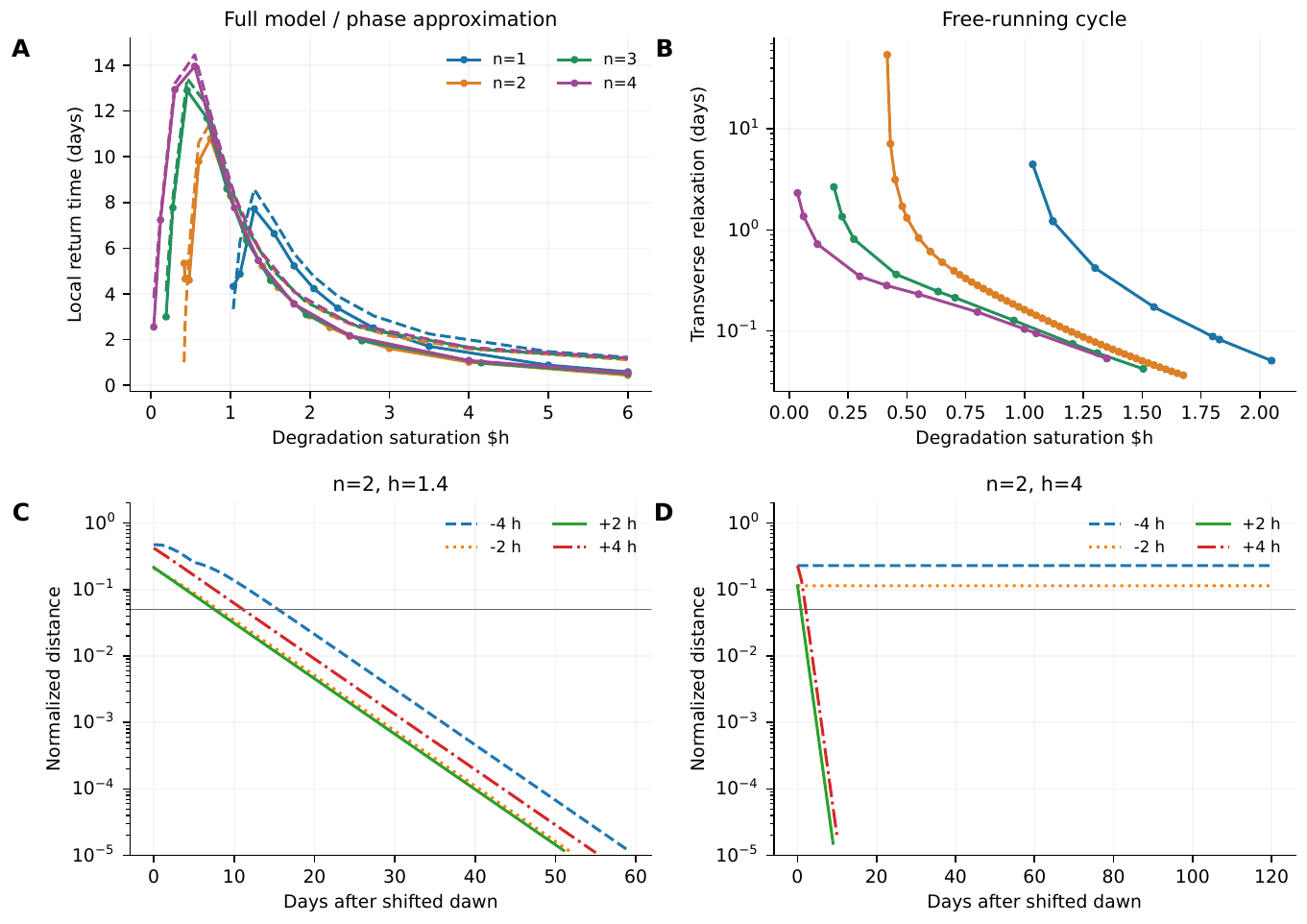}
\caption{Relaxation and recovery after finite perturbations. (A) Local relaxation time under resonant forcing, LD 12:12: full map (solid lines) and phase reduction (dashed lines), $\epsilon=0.05$. (B) Transverse relaxation time of the free-running cycle; values below the numerical floor are omitted. (C,D) Distance $d_j$ from the entrained state as a function of the number of days after shifting dawn by $-4$, $-2$, $+2$, or $+4$ h, for $n=2$ and $h=1.4$ or $4$. Horizontal line: threshold 0.05; distances below the plotting limit are omitted.}\label{fig:resetdetail}
\end{figure*}
\begin{figure*}[p]
\includegraphics[width=.98\textwidth]{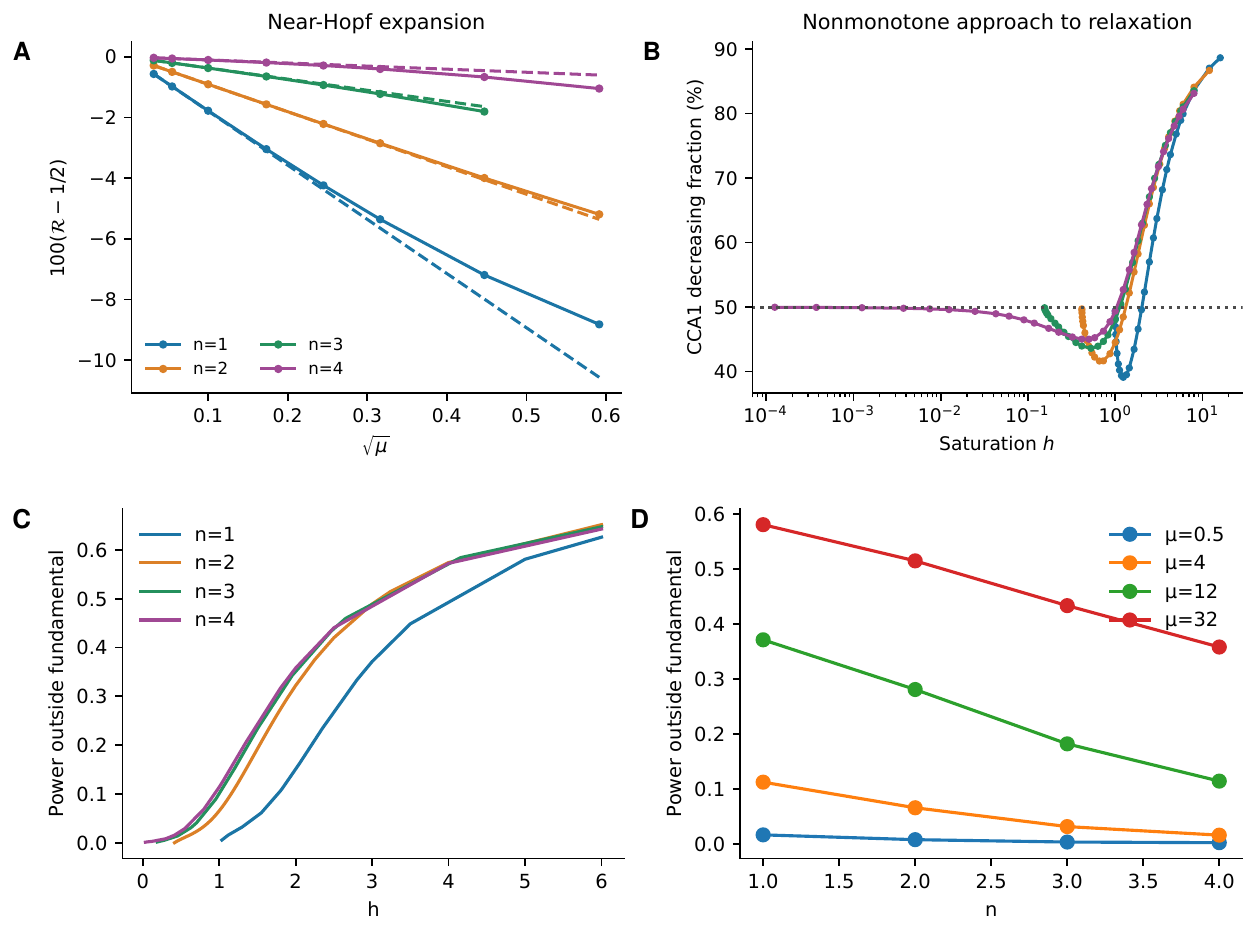}
\caption{Temporal asymmetry and distortion of free-running cycles. (A) Deviation of the CCA1 declining fraction from 50\,\% near the Hopf threshold: numerical cycles (solid lines), analytical expansion (dashed lines). (B) Declining fraction over a wide range of saturation; beyond $h=6$, only confirmed cycles are shown. (C) Mean fraction of power outside the fundamental, computed over the four species after subtracting their respective means. (D) Same measure at fixed $\mu=n(1+h)^2-4$. Colors in panels A--C identify the cooperativities; those in panel D identify the values of $\mu$.}\label{fig:morphmap}
\end{figure*}
\begin{figure*}[p]
\includegraphics[width=.90\textwidth]{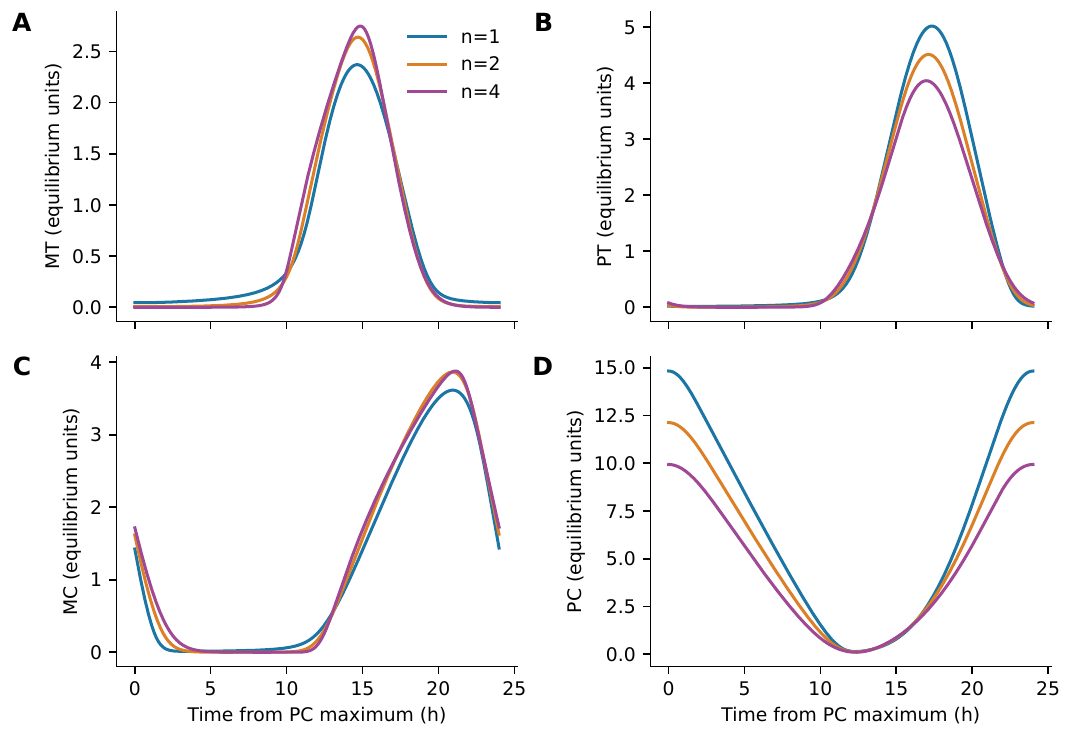}
\caption{Profiles from Fig.~\ref{fig:continuum}D without amplitude normalization: concentrations in units of their fixed-point values, for $n=1,2,4$ at fixed $\mathcal R_*$. The time origin is the maximum of CCA1 protein.}\label{fig:absR}
\end{figure*}
\begin{figure*}[p]
\includegraphics[height=.78\textheight]{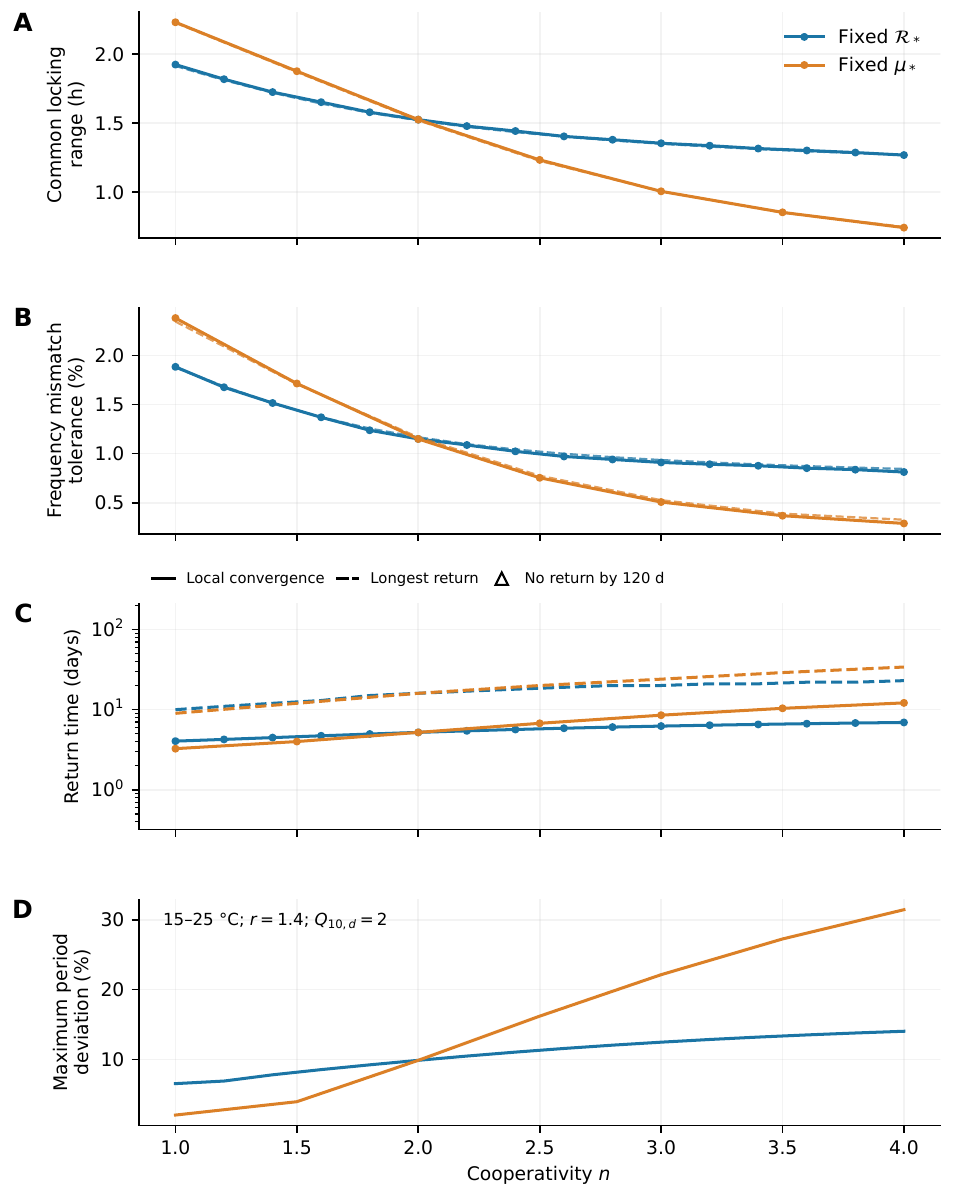}
\caption{Clock functions along the two contours defined in Appendix~\ref{app:morph}. Blue: fixed $\mathcal R_*$; orange: fixed $\mu_*$. (A) Common entrainment width $W_i$ in hours of intrinsic free-running period. (B) Centered margin $M$ about resonance, as a percentage of 24 h. (C) Local relaxation time (solid lines) and longest of the four returns after finite perturbations (dashed lines). (D) Thermal error $E_T$. The protocols are those of Fig.~\ref{fig:functions}.}\label{fig:fixedmu}
\end{figure*}
\begin{figure*}[p]
\includegraphics[height=.78\textheight]{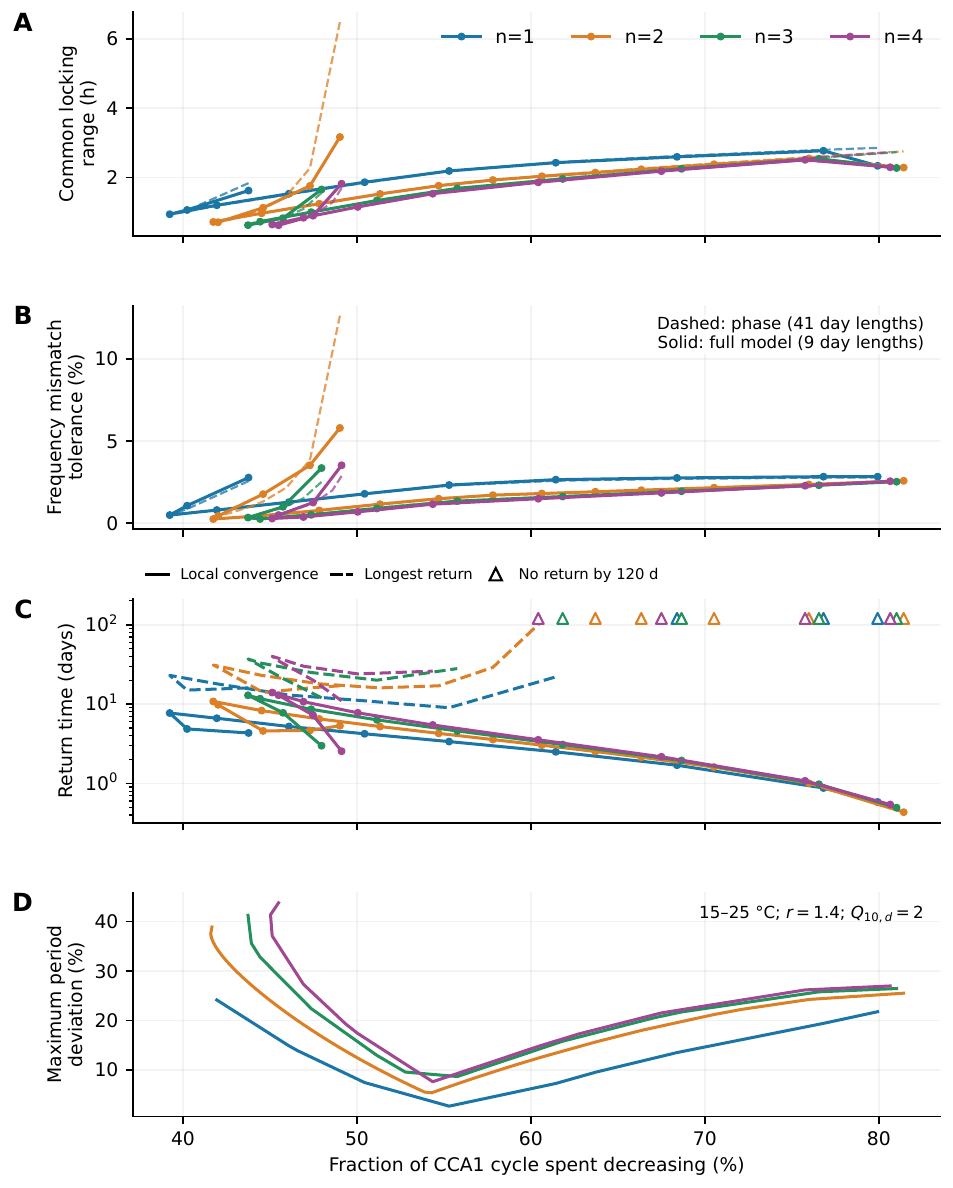}
\caption{Data from Fig.~\ref{fig:functions} plotted against the declining fraction of CCA1. (A) Common entrainment width $W_i$. (B) Centered margin $M$ about resonance. A and B also show values outside the vertical plotting limits of the main figure; dashed lines indicate phase reduction and solid lines the ODEs. (C) Local relaxation and return after finite perturbations. (D) Thermal error $E_T$. Points are connected in order of increasing saturation. Triangles in panel C indicate returns not observed within 120 days.}\label{fig:reparamR}
\end{figure*}
\begin{figure*}[p]
\includegraphics[width=.98\textwidth]{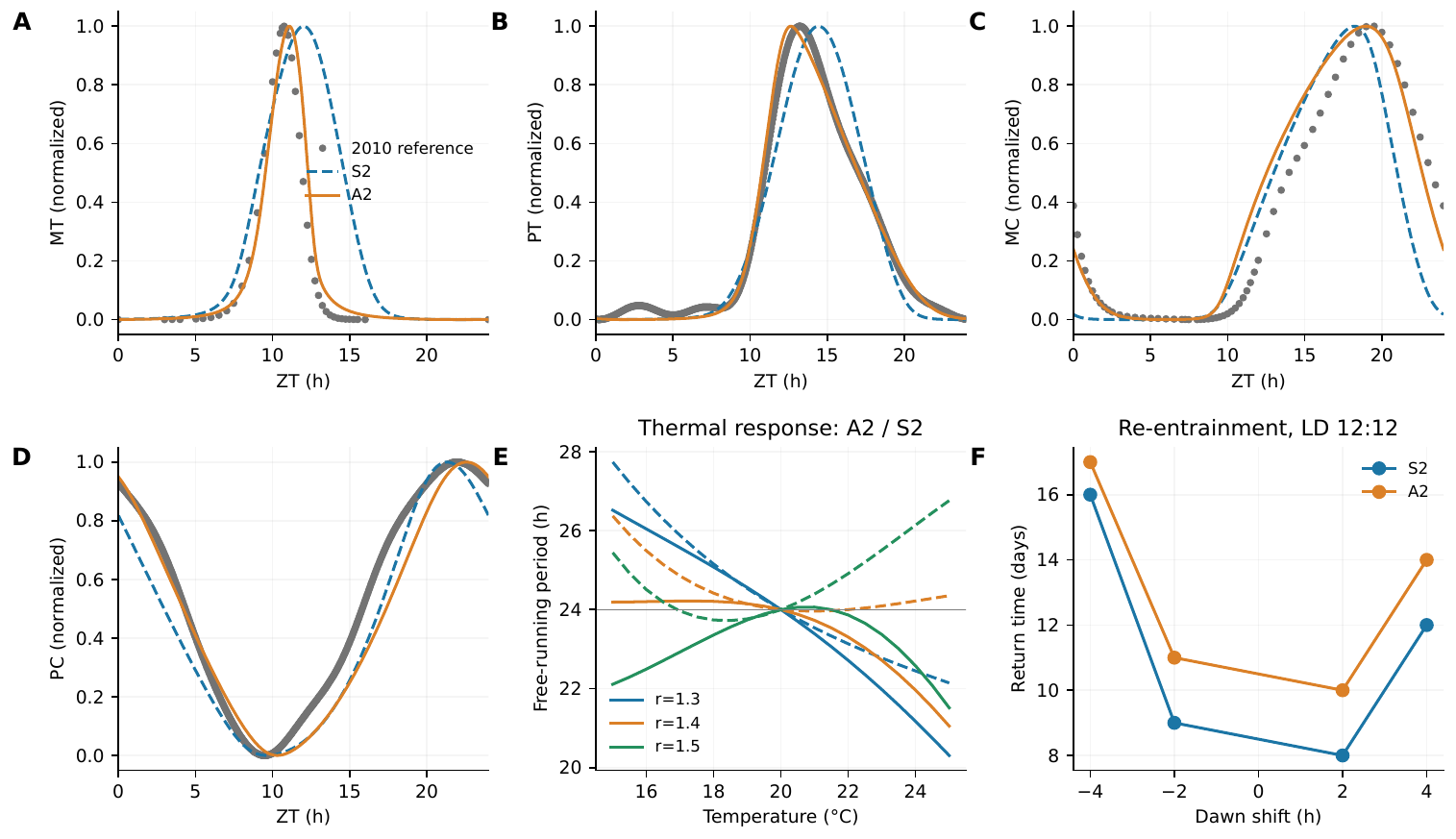}
\caption{Comparison of variants S2 and A2. (A--D) Reference profiles from 2010 (points) and normalized free-running cycles aligned by a common time shift: S2 (dashed lines), A2 (solid lines). (E) Free-running period as a function of temperature for $r=1.3,1.4,1.5$ (same line conventions, $Q_{10,d}=2$). (F) Return times after shifting dawn under LD 12:12, $\epsilon=0.05$.}\label{fig:bioextra}
\end{figure*}
\end{document}